\documentclass[11pt]{article}
\usepackage{layout, graphicx, amsmath, amsthm, amssymb, euscript, enumerate, enumitem, mathrsfs}

\usepackage{caption}
\usepackage{subcaption}

\usepackage[numbers]{natbib} 
\numberwithin{equation}{section}
\usepackage{color}
\usepackage[normalem]{ulem}
\definecolor{webgreen}{rgb}{0,.5,0}
\definecolor{webbrown}{rgb}{.8,0,0}
\definecolor{emphcolor}{rgb}{0.95,0.95,0.95}

\usepackage{hyperref}
\hypersetup{%
		colorlinks=true,
		linkcolor=webbrown,
		filecolor=webbrown,
		breaklinks=true}
\ifpdf \hypersetup{pdftex,
		bookmarksopen=true,
		bookmarksnumbered=true
	} \else \hypersetup{dvips} \fi

\usepackage{blindtext} 
\usepackage{scrextend}
\addtokomafont{labelinglabel}{\sffamily}

\usepackage[margin=1in]{geometry}
\theoremstyle{plain}
\newtheorem{teor}{Theorem}[section]

\newtheorem{prop}[teor]{Proposition}
\newtheorem{lema}[teor]{Lemma}
\newtheorem{coro}[teor]{Corollary}
\newtheorem{rem}[teor]{Remark}
\newtheorem{assump}[teor]{Assumption}

\newtheoremstyle{hyp}{}{}{\itshape}{}{}{}{3pt}{}
\theoremstyle{hyp}

\DeclareMathAlphabet{\mathpzc}{OT1}{pzc}{m}{it}

\DeclareMathOperator{\hol}{C}

\DeclareMathOperator{\expo}{e}

\newcommand{\E}{\mathbb{E}}

\newcommand{\R}{\mathbb{R}}

\newcommand{\uno}{\mathbf{1}}
\newcommand{\der}{\mathrm{d}}

\newcommand{\Pro}{\mathbb{P}}
\newcommand{\BE}{\begin{equation}}
	
	\newcommand{\EE}{\end{equation}}
\newcommand {\BA}{\begin{align}}
	\newcommand{\EA}{\end{align}}
\newcommand{\eqdef}{\raisebox{0.4pt}{\ensuremath{:}}\hspace*{-1mm}=}

\begin{document}
\begin{center}	
	{ \LARGE\bf An Optimal Dividend Problem with Terminal Value for the Dual Model under an Exponential Random Horizon}\\
		\vspace{0.2cm}
	{\large \bf Harold A. Moreno-Franco,}\footnote{Department of Statistics and Data Analysis, Laboratory of Stochastic Analysis and its Applications,  National Research University Higher School of Economics,  Russian Federation. Email: hmoreno@hse.ru.}$^{,}$\footnote{Corresponding author.}
	{\large {\bf Jos\'e-Luis P\'erez,}}\footnote{Department of Probability and Statistics, Centro de Investigaci\'on en Matem\'aticas A.C., Mexico. Email: jluis.garmendia@cimat.mx.}
	{\large\bf and  Irina V. Sindeeva}\footnote{Department of Statistics and Data Analysis, Laboratory of Stochastic Analysis and its Applications,  National Research University Higher School of Economics, Russian Federation. Email: ira.sindeeva5281@gmail.com.}\\

\end{center}
	
	\begin{abstract}
		We study an optimal dividend problem for a company whose uncontrolled surplus evolves as a spectrally positive L\'evy process. Dividend payments are governed by an admissible nondecreasing control until either ruin or an independent exponential horizon. The expected net present value of a dividend strategy accounts for both dividend payments and the corresponding terminal payoff. The terminal payoff is given by a continuous function of the controlled surplus at the exponential horizon or by a constant value at ruin. We identify a globally optimal dividend strategy in each parameter regime. While a one-barrier strategy is a natural candidate, it is not always optimal in the problem studied here. Depending on the model parameters, the terminal value at ruin, and the marginal value of the payoff at the exponential horizon, an optimal policy is a barrier strategy, a dividend barrier with a lower liquidation threshold, or immediate liquidation.
	\end{abstract}

	\section{Introduction}
	
	The classical optimal dividend problem seeks a dividend policy that maximizes the expected net present value of dividend payments to shareholders before ruin. The structure of the optimal policy depends strongly on the dynamics of the uncontrolled surplus and on the class of admissible dividend strategies. In the dual model, the surplus is modeled by a spectrally positive L\'evy process, so that downward fluctuations are continuous while positive jumps may represent occasional gains. This framework is particularly suitable for businesses whose revenues are driven by discoveries, innovations, or other irregular gains. In the classical dual dividend problem, barrier strategies constitute a natural and important class of candidate policies; see, for example, \cite{BKY2013}.
	
	We study the dual dividend problem with an independent exponential horizon $\zeta$ of rate $r>0$, in addition to ruin. If ruin occurs first, the payoff at ruin is $S$; if the exponential horizon occurs first, the terminal payoff is $w(U^\pi_\zeta)$, where $w$ is continuous, increasing, and concave.
	
	Random horizons and terminal payoffs have appeared in several related dividend models, although under different formulations. Two closely related studies in the dual model are Zhao et al. \cite{ZWYCh2015} and Yin and Wen \cite{YW2013}.  Zhao et al. study a dividend problem without capital injection in which the terminal payoff at an independent exponential horizon is linear in the surplus and the payoff at ruin is zero.  Yin and Wen, on the other hand, consider a constant payoff at ruin without an independent exponential horizon.  In both settings, a barrier strategy is optimal, with immediate liquidation optimal under suitable parameter conditions.  In a related setting, Albrecher and Thonhauser \cite{AT2012} study a random-horizon problem in the classical Cram\'er--Lundberg model and show that, for exponentially distributed claims, the optimal strategy is a barrier strategy, with the barrier possibly equal to zero.
	
	Related random-horizon dividend problems with non-exponential discounting have also been studied in time-inconsistent settings. Zhao et al. \cite{ZDZ2022} consider a spectrally negative L\'evy model with a linear terminal payoff at an independent exponential horizon and a running reward associated with the time value of ruin. Zhao et al. \cite{ZYC2023} study a dual model with a linear terminal payoff at an exponential horizon. In both works, the authors characterize equilibrium dividend strategies rather than establish global optimality over all admissible controls. These equilibrium strategies prescribe no dividend payments below a threshold and payments at the maximum admissible rate above it, with the threshold possibly equal to zero, depending on the model parameters.

	Concave terminal payoff functions have also been used in auxiliary problems arising from Markov regime-switching dividend models. Jiang and Pistorius \cite{JP2012} study a Brownian surplus process with Markov regime switching. When the drift is positive in every regime, they show that the auxiliary dividend problems preserve the concavity of the terminal payoff and admit optimal barrier strategies, leading to the optimality of regime-dependent barriers for the original switching problem. They also consider a two-regime model with negative drift in one regime and establish the optimality of a liquidation--barrier strategy under suitable conditions. In this case, the value function need not be concave. Related auxiliary problems with capital injection have been studied by Mata L\'opez et al. \cite{MNPY2024} for general L\'evy processes and by Yan and Wang \cite{YW2026} for spectrally positive L\'evy processes. In these auxiliary formulations, the terminal payoff represents the continuation value following a regime change and is determined by the value function in the subsequent regime, rather than specified independently. Under their respective assumptions, these latter works establish the concavity of the auxiliary value function and the optimality of dividend reflection at an upper barrier combined with capital injection at zero. In contrast, the terminal payoff $w$ in the present paper is prescribed independently and is received at the exponential horizon if ruin has not occurred.

	Although random horizons and terminal payoffs have been considered in various dividend models, the main contribution of this paper is to characterize how the shape of an increasing and concave terminal payoff at the exponential horizon affects the structure of the optimal dividend policy. Even under these assumptions on the terminal payoff, a barrier strategy need not be optimal. Depending on the model parameters, the payoff at ruin, and the marginal value of the terminal payoff at the exponential horizon, an optimal policy may take one of three forms: a barrier strategy, a two-threshold liquidation--barrier strategy, or immediate liquidation. Under the two-threshold strategy, the company is liquidated when the surplus reaches a lower threshold, continues operating without dividend payments between the two thresholds, and pays dividends to keep the surplus below the upper barrier. Thus, the effect of the terminal payoff is not limited to changing the optimal barrier level; it may also change the structure of the optimal policy.

Optimal dividend policies that differ from classical barrier strategies have also been identified in the literature, although they arise through different mechanisms. Lindensj\"o and Lindskog \cite{LL2020} consider a diffusion model in which liquidation is an additional stopping decision and, under suitable conditions, the optimal policy combines a lower liquidation boundary with an upper dividend barrier. Non-barrier strategies may also arise in the absence of liquidation. For instance, Azcue and Muler \cite{AM2005} obtain globally optimal band policies in a Cram\'er--Lundberg model with joint reinsurance and dividend control. Junca et al. \cite{JMP2024} establish the optimality of multibarrier strategies in a singular control problem driven by a Brownian motion with drift, where the instantaneous reward depends on the controlled surplus.

The mechanism in the dual dividend model studied here can be analyzed through the two inequalities in the HJB equation: the generator condition $[\mathcal L-\theta]v(x)+rw(x)\leq0$ and the dividend gradient constraint $v'(x)\geq1$. For the expected NPV $v^{\bar{b}}$ associated with the selected barrier strategy, the generator condition holds for all $x>0$. It therefore remains to determine whether this expected NPV satisfies the dividend gradient constraint. Although its derivative need not be monotone below the barrier, this does not preclude optimality as long as the gradient constraint is satisfied. However, when $v^{\bar{b}\,\prime}(0+)<1$, the gradient constraint fails near zero, indicating that the marginal value of retaining additional surplus under the barrier strategy is lower than the immediate dividend that could be paid. The selected barrier strategy is therefore not globally optimal. This motivates the search for an alternative strategy involving a lower liquidation threshold and an upper dividend barrier, whose global optimality is subsequently established through verification of the HJB conditions.

	A different mechanism arises in Junca et al. \cite{JMP2024}, who study a singular control problem in which the marginal reward from dividend payments depends on the surplus through a function $g$. In their model, the HJB inequalities take the form $[\mathcal L-q]v(x)\leq0$ and $v'(x)\geq g(x)$. In the dual dividend model studied here, by contrast, the marginal reward from dividends is constant, while the surplus-dependent terminal payoff $w$ enters the generator condition. The expected NPV associated with the selected single-barrier strategy in Junca et al. satisfies the gradient constraint,  but it may fail to satisfy the generator inequality, as demonstrated in cases where a multibarrier strategy is optimal. In our model, the expected NPV associated with the selected barrier strategy satisfies the generator inequality, while the gradient constraint may fail near zero. Thus, the two models differ in how surplus-dependent rewards enter the HJB equation, and the selected single-barrier strategies may fail to satisfy different HJB inequalities.

	Our main result identifies an optimal dividend strategy over the full admissible class in each parameter regime. Depending on the model parameters, the payoff at ruin, and the behavior of the right-hand derivative $w'_+$ of the terminal payoff function, we identify three regimes corresponding to different optimal policy structures. In the barrier regime, the controlled surplus is reflected at the dividend barrier $\bar b$. In the two-threshold liquidation--barrier regime, there exist $0<a^*<b^*$ such that the firm is liquidated when the surplus is at or below $a^*$, no dividends are paid while the surplus lies in $(a^*,b^*)$, and dividends reflect the controlled surplus at the upper barrier $b^*$. In the immediate-liquidation regime, the optimal value is $V_{\mathcal D}(x)=x+S$, and the initial surplus is paid out immediately. 
	
	Our analysis relies on fluctuation identities and scale functions for the spectrally negative L\'evy process dual to the surplus process. We first reformulate the random-horizon problem and establish a verification framework. We then analyze the candidate policies and derive the conditions under which each policy is optimal. The remaining sections provide the verification arguments and the scale-function calculations used to obtain the corresponding expected net present values.

\section{Formulation of the problem}

	Let $X = \{X_t : t \geq 0\}$ be a spectrally positive L\'evy process, that is, a L\'evy process with c\`adl\`ag paths and no negative jumps. The process is defined on a filtered probability space $(\Omega, \mathcal{F}, \mathbb{F}, \Pro)$, where $\mathbb{F} = \{\mathcal{F}_t : t \geq 0\}$ is the completed, right-continuous filtration generated by $X$. We exclude processes with monotone paths; in the present spectrally positive setting, this excludes both subordinators and pure negative linear drift.
	
	We denote by $\Pro_x$ the law of $X$ started at $x \in \R$ and by $\E_x$ the corresponding expectation; we write $\Pro=\Pro_{0}$ and $\E=\E_{0}$ when $X_0 = 0$.
	We parameterize the L\'evy characteristics of $X$ by $(c, \sigma, \nu)$, where $c \in \R$, $\sigma \geq 0$, and $\nu$ is a L\'evy measure concentrated on $(0, \infty)$ satisfying
	\begin{equation*}
		\int_{(0,\infty)} \Big[1 \wedge x^2\big] \nu(\der x) < \infty.
	\end{equation*}
	For $s\geq0$, the Laplace exponent of $X$ is defined by
	\begin{equation}\label{lap_exp_1}
		\psi(s)\eqdef\log \E \Big[\expo^{-sX_1}\Big] = \frac{\sigma^2}{2}s^2 + cs + \int_{(0,\infty)} \big[\expo^{-sx}-1+sx\uno_{\{0<x<1\}}\big]\nu(\der x).
	\end{equation} 
	 The function $\psi$ is continuous and convex on $[0,\infty)$ and infinitely differentiable on $(0, \infty)$. Moreover, $\psi(0)=0$ and, since $X$ is not a subordinator, $\psi(s)\to\infty$ as $s\to\infty$.

	The process $X$ has paths of bounded variation if and only if $\int_{(0,1)} x \nu(\der x) < \infty$ and $\sigma = 0$. In that case,
	\begin{equation*}
		\psi(s) = c_0s+\int_{(0,\infty)} [\expo^{-sx} - 1]\nu(\der x), \quad s \geq 0,
	\end{equation*}
	where $c_0 \eqdef c + \int_{(0,1)} x\nu(\der x)$. Since $X$ is not a subordinator, necessarily $c_{0}> 0$ in the bounded-variation case. 
	
	\begin{assump}\label{asm_1} 
		We assume that $\int_{[1,\infty)}y\nu(\der y)<\infty$. Consequently, $X_{1}$ is integrable, and we write 
		$\mu \eqdef \E[X_1] = -\psi'(0+)=-c + \int_{[1,\infty)} y\nu(\der y)$.
	\end{assump}

	\subsection{Dividend strategies with terminal payoffs and a random horizon}
	
	A strategy $\pi=\{L^{\pi}_{t}:t\geq0\}$ is a non-decreasing, right-continuous, $\mathbb F$-adapted process with $L^{\pi}_{0-}=0$. The corresponding controlled surplus process is
	\begin{equation*}
		U^{\pi}_{t}\eqdef X_t-L^{\pi}_t,\qquad t\geq0.
	\end{equation*}
	Its ruin time is defined by $\tau^{\pi}\eqdef\inf\{t\geq0:U^{\pi}_{t}<0\}$.
	
	Since $\pi$ is adapted but need not be predictable, a dividend jump may occur simultaneously with a positive jump of $X$. We adopt the convention that the jump of $X$ is observed before the dividend decision is made. Thus, the surplus available immediately before the dividend payment at time $t$ is $U_{t-}^\pi+\Delta X_t$, so that $U_t^\pi=U_{t-}^\pi+\Delta X_t-\Delta L_t^\pi$.
	
	A dividend strategy is admissible if  
	\begin{equation}\label{admissibility}
	0\leq\Delta L_t^\pi \leq U_{t-}^\pi+\Delta X_t, \qquad 0\leq t \leq \tau^\pi,\ \text{a.s.}
	\end{equation}
	and if $L^{\pi}$ remains constant after $\tau^\pi$. At time zero, we use the conventions $U_{0-}^\pi=X_0=x$, $\Delta X_0=0$, and
	\(\Delta L_0^\pi=L_0^\pi\). When $\Delta X_t=0$, \eqref{admissibility} reduces to $\Delta L_t^\pi\leq U_{t-}^\pi$. We denote the class of admissible dividend strategies by $\mathcal D$.
	
	Let $S\in\R$ be the terminal value at ruin $\tau^{\pi}$, and let $\zeta$ be an exponentially distributed random time with parameter $r>0$, independent of $\mathcal{F}_{\infty}$. If ruin has not occurred before $\zeta$, the terminal payoff is $w(U_\zeta^\pi)$, where $w:[0,\infty)\to\R$. For $\pi\in\mathcal D$, the expected NPV is
	\begin{align*}
		v^{\pi}(x)&\eqdef\E_x\Bigg[\int_{[0,\tau^\pi\wedge\zeta ]}\expo^{-qt}\der L_t^\pi+S \expo^{-q\tau^\pi}\uno_{\{\tau^\pi<\zeta\}}+\expo^{-q\zeta}w(U_\zeta^\pi)\uno_{\{\zeta<\tau^\pi\}}\Bigg],
	\end{align*}
	where $q\geq0$ is the discount rate. Throughout the paper, we write $\theta\eqdef q+r>0$. We use the convention $\expo^{-\theta\infty}=0$. Moreover, independence and the continuity of the exponential distribution imply $\Pro_x(\zeta=\tau^\pi<\infty)=0$, so no additional payoff convention is needed on the tie event. Since $\zeta$ is independent of $\mathcal{F}_{\infty}$, this functional can be rewritten as
	\begin{align*}
		v^{\pi}(x)&=\E_x\Bigg[\int_{[0,{\tau^\pi} ]}\expo^{-\theta t}\der L_t^\pi+r\int_0^{\tau^\pi}\expo^{-\theta t}w(U_t^\pi)\der t+S \expo^{-\theta\tau^\pi}\Bigg].
	\end{align*}
	Our goal is to find the value function of the problem
	\begin{equation}\label{value_dividend}
		V_{\mathcal D}(x)\eqdef\sup_{\pi\in\mathcal D}v^{\pi}(x),\qquad x\geq0,
	\end{equation}
	and, whenever one exists, to identify an optimal strategy $\pi^{*}$ whose expected NPV $v^{\pi^{*}}$ coincides with $V_{\mathcal{D}}$.

	\begin{assump}\label{a2}
	 We assume that $w$ is continuous, nondecreasing, and concave on $[0,\infty)$. Its right derivative $w'_+$ is finite and non-increasing on $(0,\infty)$. Write $w'_+(0+)=\lim_{x\downarrow0}w'_+(x)\in[0,\infty]$  and assume that
	 \begin{equation}\label{w_1}
	 	w'_+(\infty)\eqdef\lim_{x\to\infty}w'_+(x)<\frac{\theta}{r}.
	 \end{equation}
	\end{assump}

Assumption \ref{a2} accommodates several economically meaningful terminal payoffs. Empirical evidence indicates that liquidity is particularly valuable to R\&D-intensive firms facing financing frictions, because cash reserves allow them to sustain investment when external finance becomes temporarily scarce \cite{BFP2009,BP2011}. Moreover, the marginal value of corporate cash has been found to decrease with the level of cash holdings \cite{FW2006}. This suggests that additional cash reserves can provide substantial benefits when liquidity is scarce, while their marginal contribution diminishes as cash holdings increase. Motivated by these observations, consider the reduced-form specification
\begin{equation*}
	w(x)=\eta x+B\bigl[1-\expo^{-\alpha x}\bigr],
\end{equation*}
where $\eta x$ represents the recoverable value of the remaining surplus, while the second term captures an additional value associated with liquidity that increases at a diminishing rate. In the present dividend setting, this specification reflects the trade-off between current distributions and retaining cash until the exogenous terminal date.

A second specification is motivated by first-order lower partial moments, which are used to measure downside risk relative to a prescribed target in pension-fund asset--liability management \cite{AR2018,KHSV2010}. For a fund value $F$ and a target level $K$, the first-order lower partial moment is $\mathbb E[(K-F)^+]$,  the expected amount by which the fund value falls short of $K$. Motivated by this criterion, we consider the terminal payoff
\begin{equation*}
	w(x)=\eta x-\lambda[K-x]^+.
\end{equation*}
Here, $K$ is a prescribed funding or capital target, and $\lambda$ measures the marginal penalty for a shortfall below this target. Within the present dividend model, this specification can be interpreted as the terminal value of a regulated firm whose shareholders incur a proportional loss when the surplus remaining after dividend payments falls below $K$.

For $\eta\geq0$, $B\geq0$, $\alpha>0$ and $\eta<\theta/r$, the first specification satisfies Assumption \ref{a2}. Likewise, for $K>0$, $\lambda\geq0$ and $0\leq\eta<\theta/r$, the second specification satisfies the assumption. If, in addition, $\eta+B\alpha>\theta/r$ in the first case, or $\eta+\lambda>\theta/r$ in the second, then $w'_+(0)>\theta/r>w'_+(\infty)=\eta$.

	\begin{rem}\label{remark_w2}
	Define $m(x)\eqdef(r/\theta)w'_+(x)$ for $x>0$.  With the convention \(\sup\varnothing=0\), let
	\begin{equation*}
		\underline{a}_1\eqdef\sup\{x>0: m(x)>1\}\quad\text{and}\quad \overline{a}_{1}\eqdef\inf\{x>\underline{a}_{1}: m(x)<1\}.
	\end{equation*}
	Then $0\leq\underline{a}_1\leq\overline{a}_{1}<\infty$. Moreover, $ m(x)>1$ for $x\in(0,\underline{a}_1)$,  $ m(x)=1$ for $x\in(\underline{a}_1,\overline{a}_{1})$, and $ m(x)<1$ for $x>\overline{a}_1$.  No assertion is made at the endpoints, since $w'_+$ may be discontinuous. If $m$ has no non-degenerate interval on which it is equal to $1$, then $\underline a_1=\overline a_1$.
	\end{rem}
	When $w\equiv0$ and $S=0$, the formulation reduces to the classical dual dividend problem studied by Bayraktar et al. \cite{BKY2013}, with discount rate $\theta$. Zhao et al. \cite{ZWYCh2015} considered a linear terminal payoff under a random time horizon. The present paper allows a general nondecreasing, concave terminal payoff $w$, together with a terminal value $S$ at ruin.
	
	\subsection{HJB equation and verification theorem}
	
	By the dynamic programming principle, the value function is formally expected to satisfy the Hamilton--Jacobi--Bellman equation
	\begin{equation}\label{hjb_formal}
		\begin{split}
		\max\left\{[\mathcal L-\theta]v(x)+rw(x),\,1-v'(x)\right\}&=0,	\qquad x>0,\\
		\text{s.t.}\ v(0+)&=S.
		\end{split}
	\end{equation}
We say that a function $f$ is sufficiently smooth if:
\begin{enumerate}
	\item when $X$ has paths of bounded variation,   $f\in \hol^{1}(0,\infty)$;
	
	\item when $X$ has paths of unbounded variation,  $f\in \hol^{1}(0,\infty)$, $f'$ is locally absolutely continuous, and  its almost-everywhere derivative $f''$ is locally bounded on $(0,\infty)$. When $\sigma>0$, we additionally assume that there exists a finite set $\mathcal B_f\subset(0,\infty)$ such that $f\in \hol^{2}\big((0,\infty)\setminus\mathcal B_f\big)$.
\end{enumerate}
		Set $\mathcal B_f=\varnothing$ when $\sigma=0$ and define
		\begin{equation*}
			\mathcal {R}_{f}\eqdef
			\begin{cases}
				(0,\infty)\setminus\mathcal B_{f}, & \sigma>0,\\
				(0,\infty), & \sigma=0.
			\end{cases}
		\end{equation*}
	At every $x\in\mathcal R_f$ for which the integral below is finite,
	the infinitesimal generator of $X$ is defined by
	\begin{equation}\label{generator}
		\mathcal Lf(x)\eqdef \frac{\sigma^2}{2}f''(x)-cf'(x)+\int_{(0,\infty)}\left[f(x+z)-f(x)-f'(x)z\uno_{\{0<z<1\}}\right]\nu(\der z),
	\end{equation}
	where the second-order term is omitted when $\sigma=0$. In the bounded-variation case, the change-of-variables formula applies. In the unbounded-variation case, the local absolute continuity of $f'$ gives the density $f''$ in the second-order term of the Meyer--It\^o formula. When $\sigma>0$, the occupation-time formula implies that the finite exceptional set $\mathcal B_f$ contributes zero to this term.
	
	The proof of the following proposition is given in Appendix \ref{A1}.
	\begin{prop}[Verification theorem]\label{ver_1.2}
			Let $\pi^*\in\mathcal D$ be an admissible dividend strategy. Assume that its expected NPV $v^{\pi^*}$ has at most linear growth, is sufficiently smooth, and satisfies
			\begin{equation}\label{hjb_{1}}
				\begin{split}
					[\mathcal L-\theta]v^{\pi^*}(x)+rw(x)&\leq0,\qquad x\in\mathcal R_{v^{\pi^*}},\\
					v^{\pi^{*}\,\prime}(x)&\geq1, \qquad x\in(0,\infty),\\
					v^{\pi^*}(0+)&=S.
				\end{split}
			\end{equation}
			Then $\pi^*$ is optimal and $v^{\pi^{*}}(x)=V_{\mathcal D}(x)$ for $x\geq0$.
	\end{prop}

	The two terms in the HJB equation distinguish regions with a strict gradient or generator inequality. Let $v$ be a sufficiently smooth function satisfying \eqref{hjb_formal}, and define
	\begin{align*}
		\mathcal C_v&\eqdef \left\{x\in\mathcal{R}_{v}:
		[\mathcal L-\theta]v(x)+rw(x)=0,\  v'(x)>1\right\},\\
		\mathcal A_v &\eqdef\left\{x\in\mathcal{R}_{v}: [\mathcal L-\theta]v(x)+rw(x)<0,\ v'(x)=1\right\},\\
		\mathcal I_v&\eqdef(0,\infty)\setminus[\mathcal C_v\cup 	\mathcal A_v].
	\end{align*}
	The set $\mathcal C_v$ is the strict continuation region, where the marginal value of surplus exceeds the unit dividend. The set $\mathcal A_v$ is the region where the generator inequality is strict and the gradient constraint holds with equality. The remaining set $\mathcal I_v$ consists of the exceptional points and the points in $\mathcal R_v$ at which both HJB terms vanish.

	In the positive-barrier regime below, $\mathcal C_v=(0,\bar b)$ and $\mathcal A_v=(\bar b,\infty)$. When a lower liquidation threshold is also optimal, $\mathcal C_v=(a^*,b^*)$ and $\mathcal A_v=(0,a^*)\cup(b^*,\infty)$. The optimal strategies for these regions are established in the subsequent proofs.
	
	\subsection{Barrier strategies}\label{barrier1}
	We examine the expected NPV associated with the barrier strategy $\pi^b$, for $b\geq0$, and with the two-threshold liquidation-barrier strategy $\pi^{a,b}$, for $0<a<b$. Under the first strategy, dividends are paid whenever the surplus exceeds $b$, and the strategy is followed until ruin. More precisely, for $b\geq0$, define
		\begin{equation}\label{r1.1}
		\widehat{L}_t^b := \sup_{0 \leq s \leq t} [X_s- b] ^{+}\quad\text{and}\quad\widehat {U}_t^b \eqdef X_t-\widehat{ L}_t^b.
	\end{equation}
	Set $\tau^b \eqdef\inf \Big\{ t> 0: \widehat{U}_t^b < 0\Big\}$. The admissible barrier strategy is obtained by stopping the dividend
	process at ruin,
	\begin{equation}\label{r1.2}
		L_t^b\eqdef\widehat L_{t\wedge\tau^b}^b\quad\text{and}\quad U_t^b\eqdef X_t-L_t^b.
	\end{equation}
	Its expected NPV is denoted by
	\begin{align*}
		v^b (x)= \E_x \Bigg[ \int_{[0,{\tau^b}] }\expo^{-\theta t}\der L_t^b + r\int_0^{\tau^b} \expo^{-\theta t}w(U_t^{b}) \der t+S\expo^{-\theta \tau^{b}}\Bigg], \quad x \geq 0.
	\end{align*}

	The two-threshold liquidation-barrier strategy $\pi^{a,b}$ liquidates all available surplus when the controlled surplus lies in $(0,a]$, does not intervene while it lies in $(a,b)$, and pays dividends whenever it exceeds $b$. The upper-barrier policy is followed until the reflected surplus first reaches $a$, at which time the remaining surplus is paid as a lump-sum dividend. Formally, set $\eta^{a,b}\eqdef\inf\{t>0:\widehat{U}^{b}_{t}< a\}$, where $\widehat{U}^{b}$ and $\widehat{L}^{b}$ are as in \eqref{r1.1}, and define
		\begin{equation}\label{r2.1}
		L_t^{a,b} \eqdef
		\begin{cases}
			x & x\leq a,\\
			\widehat{L}^{b}_{t\wedge\eta^{a,b}}+a\uno_{\{t\geq\eta^{a,b}\}},&x>a,
		\end{cases}\quad t\geq0.
	\end{equation}
	The corresponding controlled process is defined by
	\begin{equation*}
		U_t^{a,b} \eqdef X_t - L_t^{a,b}.
	\end{equation*}

For $0\leq x\leq a$, we have $\eta^{a,b}=0$ by right continuity when $x<a$, and by regularity of zero for $(-\infty,0)$ and $\widehat U_s^b-a\leq X_s-X_0$ when $x=a$. For $x>a$, reflection at $b$ preserves the absence of negative jumps, so $\widehat U_{\eta^{a,b}}^b=a$ on $\{\eta^{a,b}<\infty\}$. In both cases the liquidation dividend leaves the controlled surplus at zero. The strong Markov property of $X$ at $\eta^{a,b}$ and regularity of zero for $(-\infty,0)$ then give $\tau^{a,b}=\eta^{a,b}$ almost surely. The corresponding expected NPV is denoted by
	\begin{align}\label{v_ab} 
		v^{a,b} (x)= \E_x \Bigg[ \int_{[0,{\eta^{a,b}} ]}\expo^{-\theta t}\der L_t^{a,b} + r\int_0^{\eta^{a,b}} \expo^{-\theta t}w(U_t^{a,b}) \der t+S\expo^{-\theta \eta^{a,b}}\Bigg], \quad x \geq 0.
	\end{align}
	
	\subsection{Preliminaries}

	We now recall the $q$-scale function associated with the spectrally negative L\'evy process obtained by duality. More precisely, let $Y_t \eqdef-X_t$, $t\geq 0$. Since $X$ is spectrally positive, $Y$ is spectrally negative. Moreover, the Laplace exponent of $Y$ is $\log\E[\expo^{sY_{1}}]=\log\E[\expo^{-sX_{1}}]=\psi(s)$ for $s\geq0$, where $\psi$ is defined in \eqref{lap_exp_1}. Thus, fluctuation identities for spectrally negative L\'evy processes can be applied to $Y$ and then translated back to the original spectrally positive surplus process $X$ by duality.
	
	 For each $q \geq 0$, there exists a unique function $W^{(q)}: \R \rightarrow [0, \infty)$, called the $q$-scale function, such that $W^{(q)}(x) = 0$ for all $x<0$ and its restriction to $[0,\infty)$ is continuous. Under our standing exclusion of processes with monotone paths, it is strictly increasing on $(0, \infty)$. It is characterized by its Laplace transform,
	$$\int_0^\infty \expo^{-s x} W^{(q)}(x) \der x = \frac{1}{\psi(s) - q}, \quad s > \Phi(q),$$
	where  $\Phi(q) \eqdef \sup \{s \geq 0: \psi(s) = q\}.$ Since $\psi$ is continuous and convex on $[0,\infty)$, $\psi(0)=0$, and $\psi(s)\to\infty$ as $s\to\infty$, the quantity $\Phi(q)$ is well-defined. Moreover, $\Phi(q)>0$ whenever $q>0$.
	
	The function $Z^{(q)} (x)$ is defined by
	$$Z^{(q)}(x) \eqdef 1 + q \int_0^x W^{(q)}(y)\der y, \quad x \in \R.$$
	We also define, for $x \in \R$, 
	$$\overline{W}^{(q)}(x)\eqdef \int_0^x W^{(q)}(y)\der y\quad \text{and}\quad\overline{Z}^{(q)}(x) \eqdef \int_0^x Z^{(q)}(y) \der y = x + q \int_0^x \int_0^y W^{(q)}(z) \der z\der y.$$
	Since $W^{(q)}(x)=0$ on $(-\infty, 0)$, we have
	\begin{equation*}
		\overline{W}^{(q)}(x) = 0, \quad  Z^{(q)}(x) = 1 \quad \text{and} \quad  \overline{Z}^{(q)}(x) = x, \quad  \text{for} \ x \leq 0.
	\end{equation*}

	\begin{assump}\label{assump_scale_smoothness}
		We assume that either $X$ has unbounded variation or $\nu$ is absolutely continuous with respect to the Lebesgue measure.
	\end{assump}
	
	\begin{rem}\label{Rem1}
	\begin{enumerate}
		\item The scale function $W^{(q)}$ is differentiable a.e. Under Assumption \ref{assump_scale_smoothness}, $W^{(q)}\in\hol^1(\R\setminus\{0\})$; see, for instance,
		Lemma 2.4 in \cite{KKR2013}. Moreover, if $\sigma>0$, then $W^{(q)}\in\hol^2(\R\setminus\{0\})$; see \cite[Theorem 3.10]{KKR2013}.
		
		\item Regarding the asymptotic behaviour of $W^{(q)}$ near the origin, Lemmas 3.1 and 3.2 of \cite{KKR2013} yield
		$$W^{(q)}(0+) = \begin{cases}
			0, & \text{if} \ X \ \text{is of unbounded variation},\\
			\frac{1}{c_0}, & \text{if} \ X \  \text{is of bounded variation},
		\end{cases}$$
		and
		$$W^{(q)\prime}(0+) = \begin{cases}
			\frac{2}{\sigma^2}, & \text{if} \ \sigma > 0,\\
			\infty, & \text{if} \ \sigma = 0\  \text{and} \ \nu(0, \infty) = \infty,\\
			\frac{q+\nu(0,\infty)}{c_0^2}, & \text{if}\  \sigma=0\ \text{and}\ \nu(0,\infty)<\infty.
		\end{cases}$$
		
		\item Under the Esscher transform with parameter $\Phi(q)$, the corresponding zero-scale function is $W_{\Phi(q)}(x)\eqdef\expo^{-\Phi(q)x}W^{(q)}(x)$; for more details, see, e.g., \cite[p. 89]{Loeffen08}.
		
		\item  By the excursion-theoretic representation of scale functions, see \cite[Section 8.2]{Kyp2014} and \cite[Section 2]{KKR2013}, the map $x\mapsto W^{(q)\prime}(x)/W^{(q)}(x)$ is non-increasing on $(0,\infty)$ whenever $W^{(q)}$ is differentiable. In the non-smooth case,  the corresponding  statement is understood in terms of  one-sided derivatives. 
		
		Separately, for $q>0$, the map $x\mapsto W^{(q)}(x)/Z^{(q)}(x)$ is non-decreasing. Indeed, the Esscher representation gives $\frac{W^{(q)\prime}(x)}{W^{(q)}(x)}=\Phi(q)+\frac{W_{\Phi(q)}'(x)}{W_{\Phi(q)}(x)}\geq\Phi(q),$ whereas the one-sided exit identity \cite[Theorem 2.6(i)]{KKR2013} gives $Z^{(q)}(x)-\frac{q}{\Phi(q)}W^{(q)}(x)\geq0.$ Hence, $\frac{qW^{(q)}(x)}{Z^{(q)}(x)}\leq\Phi(q)$. Consequently,
		\begin{equation*}
		\biggl[\frac{W^{(q)}}{Z^{(q)}}\biggr]'(x)=\frac{W^{(q)}(x)}{Z^{(q)}(x)}\biggl[\frac{W^{(q)\prime}(x)}{W^{(q)}(x)}-\frac{qW^{(q)}(x)}{Z^{(q)}(x)}\biggr]\geq0.
		\end{equation*}
		
	\end{enumerate}
	
	\end{rem}

	\section{Optimal dividend problem in the dual model}
	
	In this section, we analyse the dividend problem introduced in \eqref{value_dividend}. We first derive a representation of the expected NPV $v^{b}$ associated with the barrier strategy $\pi^{b}$ defined in \eqref{r1.1}--\eqref{r1.2}; see Proposition \ref{vf1}. We then establish regularity properties of $v^{b}$ and identify a candidate threshold $\bar{b}$ for the strategy $\pi^{\bar{b}}$. We then give the parameter conditions for optimality of the barrier strategy, the strategy with a lower liquidation threshold and an upper dividend barrier, and immediate liquidation.
	
	The proof of the next result is given in Appendix \ref{B.1}.

	\begin{prop}\label{vf1}
		If $x\geq0$ and $b>0$, then
			\begin{equation}\label{v^{b}}
			v^b(x) = \begin{cases}
				- \kappa^{(\theta)}(b-x) + \frac{Z^{(\theta)}(b-x)}{Z^{(\theta)}(b)}[g_{1}(b)-A]
				+ \frac{r}{\theta}w(x) + \int_x^b m(y) Z^{(\theta)}(y-x) \der y , & 0 \leq  x \leq  b,\\
				x - b + v^b(b), & x > b,
			\end{cases}
		\end{equation}
		where
		\begin{align}
			\kappa^{(\theta)}(x)&\eqdef\overline{Z}^{(\theta)}(x)+ \frac{\psi^{\prime}(0+)}{\theta},\notag\\
			g_{1}(b)&\eqdef \int_0^bh(y)Z^{(\theta)}(y)\der y,\label{e2.6}\\
			h(y)&\eqdef1- m(y),\label{e2.7}\\
			A&\eqdef\frac{r}{\theta} w(0)-\frac{\psi^{\prime}(0+)}{\theta}  -S.\label{e2.8}
		\end{align}
	\end{prop}
	\begin{rem}
		Proposition \ref{vf1} concerns positive barriers. When $b=0$, the strategy $\pi^0$ liquidates the company immediately. Indeed, $\widehat L_0^0=x$ and $\widehat U_0^0=0$, and the regularity of $0$ for $(-\infty,0)$ implies that $\tau^0=0$ almost surely. Consequently,
		\begin{equation*}
		v^0(x)=x+S,\qquad x\geq0.
		\end{equation*}
	\end{rem}
	Differentiating with respect to $x$ and then taking the right derivative of $v^{b\,\prime}$, we obtain, for every $x\in(0,b)$,
		\begin{align}\label{v^{b}_prime}
		v^{b\,\prime} (x) &= Z^{(\theta)}(b - x) - \frac{\theta W^{(\theta)}(b - x)}{Z^{(\theta)}(b)} [g_{1}(b)-A]\notag\\
		&\quad- \theta \int_x^b m(y) W^{(\theta)}(y-x)\der y,\\
		v^{b \,\prime\prime}(x+)& =- \theta W^{(\theta)}(b-x) + \frac{\theta W^{(\theta)\prime}(b - x)}{Z^{(\theta)}(b)}[g_{1}(b)-A ]\notag\\
		&\quad+\theta m(x)W^{(\theta)}(0) + \theta\int_x^b m(y)W^{(\theta)\prime}(y-x) \der y.	\label{v^{b}_prime_prime}
	\end{align}

	The preceding identities yield the following result.
	\begin{coro}[Smoothness of $v^{b}$]
		For every $b>0$, the following assertions hold:
		\begin{enumerate}
		\item If $X$ has paths of bounded variation, $v^{b} \in \hol^1 ((0, \infty) \backslash \{b\})$.
		\item If $X$ has paths of unbounded variation, $v^{b} \in \hol^2 ((0, \infty) \backslash \{b\})$. 
		\end{enumerate}
	\end{coro}

Notice that if $\bar{b}>0$ satisfies
\begin{equation}\label{eq_for_b}
	g_{1}(\bar{b})=A, 
\end{equation}
with $g_{1}$ and $A$ as in \eqref{e2.6} and \eqref{e2.8}, respectively, then,  \eqref{v^{b}_prime}--\eqref{v^{b}_prime_prime} imply that $v^{\bar{b}}\in\hol^{1}(0,\infty)$ when $X$ has paths of  bounded variation and $v^{\bar{b}}\in\hol^{2}(0,\infty)$ when $X$ has paths of  unbounded variation. This smooth-fit conclusion concerns the positive candidate $\bar b>0$; the zero-barrier case is treated separately in Remark \ref{opt1}.

We now determine when a solution $\bar b$ of \eqref{eq_for_b}, selected below in \eqref{bar1}, yields an optimal barrier strategy for \eqref{value_dividend}. By Remark \ref{remark_w2}, the function $g_1$, given by \eqref{e2.6}, is strictly decreasing on $(0,\underline a_1)$, constant on $[\underline a_1,\overline a_1]$, and strictly increasing on $(\overline a_1,\infty)$. Hence, it attains its minimum throughout $[\underline a_1,\overline a_1]$. Moreover, $g_1(0)=0$ and $g_1(b)\to\infty$ as $b\to\infty$. If $\underline a_1>0$, there exists a unique $a_2>\overline a_1$ such that $g_1(a_2)=0$.

We first consider the parameter regime $A>g_1(\overline a_1)$. In this regime, define
\begin{equation}\label{bar1}
	\bar b\eqdef
	\inf\bigl\{b>0:g_1(u)>A\ \text{for every }u\in(b,\infty)\bigr\}.
\end{equation}

Then $g_1(\bar b)=A$ and $\bar b>\overline a_1$. If $A>0$, then $\bar b$ is the unique positive solution of \eqref{eq_for_b}. If $A\in(g_1(\overline a_1),0)$, equation \eqref{eq_for_b} has exactly two positive solutions, and \eqref{bar1} selects the larger one. Finally, if $A=0$, the inequality $0=A>g_1(\overline a_1)$ implies $\underline a_1>0$. In this case, the non-negative solutions are $0$ and $a_2$, and \eqref{bar1} selects $a_2$.

For completeness, if $A=g_1(\overline a_1)$, the set of non-negative solutions of \eqref{eq_for_b} is $[\underline a_1,\overline a_1]$. If $A<g_1(\overline a_1)$, equation \eqref{eq_for_b} has no non-negative solution.

Thus, the regime $A>g_1(\overline a_1)$ guarantees the existence of the positive candidate $\bar b>\overline a_1$, but does not imply the optimality of the associated strategy $\pi^{\bar b}$. In the following subsections, we show that the candidate value function satisfies $[\mathcal L-\theta]v^{\bar b}(x)+rw(x)\leq 0$ for all $x\in\mathcal{R}_{v^{\bar b}}$, and determine the conditions under which the gradient constraint $v^{\bar b,\prime}(x)\geq 1$ holds for all $x>0$. When this constraint fails, we consider a two-threshold strategy involving liquidation at a lower threshold and dividend reflection at an upper threshold. We also identify the parameter regime in which immediate liquidation becomes optimal.
	
	\subsection{Selection of a candidate optimal barrier} 

	In this subsection, we determine when the expected NPV $v^{\bar{b}}$ satisfies the HJB inequalities in \eqref{hjb_{1}}. We begin with the generator inequality.
	
	For a sufficiently smooth function $f$, define
	\begin{equation}\label{eq5.0.1}
	\mathcal H_f(x) \eqdef[\mathcal L-\theta]f(x)+rw(x).
	\end{equation}
	
	\begin{lema}\label{ver1}
		Let $\bar{b}$ be defined by \eqref{bar1}. In particular, $\bar b>\overline a_1\geq0$. Then
		\begin{equation*}
			\mathcal{H}_{v^{\bar{b}}}(x)
			\begin{cases}
				=0&\text{if}\ x\in(0,\bar{b}],\\
				<0&\text{if}\ x\in(\bar{b},\infty).
			\end{cases}
		\end{equation*}
	\end{lema}
	
	\begin{proof}
			Using $g_1(\bar b)=A$ in \eqref{v^{b}}, we obtain
		\begin{align}
			v^{\bar b}(x)&=-\kappa^{(\theta)}(\bar b-x)+\frac r\theta w(x)+\int_x^{\bar b}m(y)Z^{(\theta)}(y-x)\der y\quad x\in(0,\bar b).
		\label{barrier-profile-for-generator}\end{align}
		Since $w$ is concave, it is locally absolutely continuous. Hence, recalling that $m=\frac{r}{\theta} w'_+$ and  using integration by parts,
		\begin{align}
			\frac r\theta w(x)+\int_x^{\bar b}m(y)Z^{(\theta)}(y-x)\der y
			&=\frac r\theta w(\bar b)Z^{(\theta)}(\bar b-x)-\int_x^{\bar b}rw(y)W^{(\theta)}(y-x)\der y.
		\label{barrier-running-reward-convolution}\end{align}
			Moreover, the standard scale-function identities (see the proofs of Theorem 2 in \cite{BKY2013} and Lemma 4.5 in \cite{EY}) yield
			\begin{align}
				&[\mathcal L-\theta] \kappa^{(\theta)}(\bar b-x)=0,\notag\\
				&[\mathcal L-\theta]\left[\frac r\theta w(\bar b)Z^{(\theta)}(\bar b-x)-\int_x^{\bar b}rw(y)W^{(\theta)}(y-x)\der y\right]=-rw(x).
			\label{barrier-generator-identities}\end{align}
		Therefore,
		\begin{equation*}
			\mathcal H_{v^{\bar b}}(x)
			=[\mathcal{L}-\theta]v^{\bar b}(x)+rw(x)=0,
			\qquad x\in(0,\bar b).
		\end{equation*}
		
		At $x=\bar b$, we have
		\begin{equation*}
			v^{\bar b}(\bar b)
			=-\frac{\psi'(0+)}{\theta}
			+\frac r\theta w(\bar b),
			\qquad
			v^{\bar b\,\prime}(\bar b)=1.
		\end{equation*}
		Moreover, when $\sigma>0$, $v^{\bar b\,\prime\prime}(\bar b)=0$, since $v^{\bar b}$ is twice continuously differentiable at $\bar b$ and
		is affine on $(\bar b,\infty)$. Since $v^{\bar b}(\bar b+z)-v^{\bar b}(\bar b)=z$, $z>0$, Assumption \ref{asm_1} and the definition of the generator yield $\mathcal L v^{\bar b}(\bar b)=-\psi'(0+)$. Consequently, $\mathcal H_{v^{\bar b}}(\bar b)
		=-\psi'(0+)-\theta v^{\bar b}(\bar b)+rw(\bar b)=0$.

		For $x>\bar b$, the function \(v^{\bar b}\) is affine with slope one. Hence, again using Assumption \ref{asm_1},
		\begin{align*}
			\mathcal H_{v^{\bar b}}(x)
			&=-c+\int_{[1,\infty)}z\nu(\der z)
			-\theta v^{\bar b}(x)+rw(x)\notag\\
			&=-\psi'(0+)-\theta v^{\bar b}(x)+rw(x).
		\end{align*}
		Moreover, since $g_1(\bar b)=A$, the representation
		\eqref{v^{b}} gives $v^{\bar b}(\bar b)=-\frac{\psi'(0+)}{\theta}+\frac r\theta w(\bar b)$. Consequently,
		\begin{align*}
		\lim_{x\downarrow\bar b}\mathcal H_{v^{\bar b}}(x)=-\psi'(0+)-\theta v^{\bar b}(\bar b)+rw(\bar b)=0.
		\end{align*}
		It therefore remains to show that $\mathcal H_{v^{\bar b}}$ is strictly decreasing on $(\bar b,\infty)$. Its right derivative satisfies
		\begin{equation*}
			\frac{\partial^+}{\partial x} \mathcal{H}_{v^{\bar{b}}}(x) = -\theta h(x)< 0, \quad x>\bar{b},
		\end{equation*}
		where the strict inequality follows from $\bar b>\overline a_1$ and $m(x)<1$ for $x>\overline a_1$. Since $w$ is concave, $\mathcal H_{v^{\bar b}}$ is concave on $(\bar b,\infty)$. Hence it is strictly decreasing there, and $\mathcal H_{v^{\bar b}}(x)<0$ for  $x>\bar b$. This completes the proof.
	\end{proof}
	
	\subsubsection{Optimality of the one-barrier strategy}
	
	We now determine when $v^{\bar b}$ satisfies the gradient condition in \eqref{hjb_{1}}. We distinguish the cases $m(0+)\leq1$ and $m(0+)>1$. In the first case, the inequality $v^{\bar b\,\prime}>1$ on $(0,\bar b)$ follows from the strict monotonicity of $v^{\bar b\,\prime}$. 
	
	\begin{lema}\label{l1}
		If  $  m(0+)\leq1$ and $A>0$, then $v^{\bar{b}\,\prime}$ is strictly decreasing on $(0,\bar{b})$.
	\end{lema}
	
	\begin{rem}\label{opt1}
		Since $v^{\bar{b}\,\prime}(\bar{b}-)=1$, Lemma \ref{l1} implies that $v^{\bar{b}\,\prime}>1$ on $(0,\bar{b})$ whenever $m(0+)\leq1$ and $A>0$, with $A$ as in \eqref{e2.8}. Together with Lemma \ref{ver1}, this shows that the expected NPV $v^{\bar{b}}$ associated with $\pi^{\bar{b}}$ satisfies the HJB inequalities in \eqref{hjb_{1}}. Moreover, evaluating \eqref{v^{b}} at zero and using $g_1(\bar b)=A$, we obtain $\int_0^{\bar b}m(y)Z^{(\theta)}(y)\,\der y
		=\overline Z^{(\theta)}(\bar b)-A$, and hence $v^{\bar b}(0+)=S$. Therefore, applying Proposition \ref{ver_1.2}, we conclude that $\pi^{\bar{b}}$ is an optimal strategy and $V_{\mathcal{D}}(x)=v^{\bar{b}}(x)$ for $x\geq0$ whenever  $  m(0+)\leq1$  and $A>0$. 
		
		 If, instead,  $  m(0+)\leq1$  and $A\leq0$, set $\bar{b}=0$. The strategy  $\pi^0$ pays out the entire initial surplus and
		 liquidates the company immediately. Its expected NPV is $v^{0}(x)=x+S$ for $x\geq0$. In particular, $v^{0\,\prime}(x)=1$ and $v^{0}(0+)=S$. Moreover, $\mathcal H_{v^0}(x)=-\psi'(0+)-\theta(x+S)+rw(x)$, and therefore
		 \begin{equation*}
		 \mathcal H_{v^0}(0+)=\theta A\leq0\quad\text{and}\quad\mathcal H_{v^0}'(x+)=-\theta h(x)\leq0,
		 \end{equation*}
		 because $m(x)\leq m(0+)\leq1$. Thus $\mathcal H_{v^0}(x)\leq0$ for every $x>0$, and Proposition \ref{ver_1.2} shows that the immediate-liquidation strategy $\pi^{0}$ is optimal.
		 
	\end{rem}
	
	\begin{proof}[Proof of Lemma \ref{l1}]
		Since \(g_1(\bar b)=A\), equation \eqref{v^{b}_prime} gives, for
		\(x\in(0,\bar b)\),
		\begin{equation*}
			v^{\bar b\,\prime}(x)=1+\theta\int_x^{\bar b}h(y)W^{(\theta)}(y-x)\der y,
		\end{equation*}
		 with $h$ as in \eqref{e2.7}. Since $m$ is non-increasing and $m(0+)\leq1$, the function $h$ is non-negative and non-decreasing. Moreover, $h$ is strictly positive on a set of positive Lebesgue measure, since $Z^{(\theta)}(y)>0$ and $g_1(\bar b)=\int_0^{\bar b}h(y)Z^{(\theta)}(y)\,\der y=A>0$. Thus, for $0<x<t<\bar b$,
		\begin{align*}
			v^{\bar b\,\prime}(x)-v^{\bar b\,\prime}(t)
			&=\theta\int_x^t h(y)W^{(\theta)}(y-x)\der y+\theta\int_t^{\bar b}h(y)
			\Bigl[W^{(\theta)}(y-x)-W^{(\theta)}(y-t)\Bigr]\der y.
		\end{align*}
		Both terms are non-negative. The second one is strictly positive because $W^{(\theta)}$ is strictly increasing and, by the monotonicity of $h$, the function $h$ is positive on a terminal subinterval of $(t,\bar b)$. Therefore, $v^{\bar b\,\prime}(x)>v^{\bar b\,\prime}(t)$, which proves that $v^{\bar b\,\prime}$ is strictly decreasing on $(0,\bar b)$.
	\end{proof}

For $0\leq a\leq b$ define
\begin{equation}\label{gradient-integral}
	H(a,b)\eqdef\int_a^b h(y)W^{(\theta)}(y-a)\der y.
\end{equation}
The function $H$ is jointly continuous for $0\leq a\leq b$. Indeed, on each region $0\leq a\leq b\leq B$, this follows by dominated convergence with the integrable bound $W^{(\theta)}(B)|h(y)|$ on $(0,B)$, since $\int_0^B w'_+(y)\,dy=w(B)-w(0)$.

\begin{lema}\label{barrier-gradient}
Assume that $m(0+)>1$ and let $\bar b>\overline a_1$ be the candidate in \eqref{bar1}. The inequality $v^{\bar b\,\prime}(x)\geq1$ for every $x>0$ holds if and only if $H(0,\bar b)\geq0$. In that case $v^{\bar b\,\prime}(x)>1$ for $0<x<\bar b$.
\end{lema}

\begin{proof}
	Since $g_1(\bar b)=A$, by \eqref{v^{b}_prime}, it gives $v^{\bar b\,\prime}(x)=1+\theta H(x,\bar b)$ for $0<x<\bar b$. At and above $\bar b$ the derivative is one by smooth fit and the affine continuation. If $H(0,\bar b)<0$, continuity implies that $H(x,\bar b)<0$ for all sufficiently small $x>0$, and hence $v^{\bar b\,\prime}(x)<1$ for such $x$. This proves necessity by contraposition.

	Suppose that $H(0,\bar b)\geq0$. For $\underline a_1\leq x<\bar b$, the integrand in $H(x,\bar b)$ is nonnegative, and it is strictly positive on $(x\vee\overline a_1,\bar b)$. Now let $0<x<\underline a_1$. The ratio $y\mapsto W^{(\theta)}(y-x)/W^{(\theta)}(y)$ is non-decreasing for $y>x$ because $W^{(\theta)\prime}/W^{(\theta)}$ is non-increasing.  Using the monotonicity of this ratio and the sign of $h$ on either side of $\overline a_1$, we obtain
	\begin{align*}
		H(x,\bar b)
		&\geq \frac{W^{(\theta)}(\overline a_1-x)}{W^{(\theta)}(\overline a_1)}
		\int_x^{\bar b}h(y)W^{(\theta)}(y)\der y,\\
		\int_x^{\bar b}h(y)W^{(\theta)}(y)\der y
		&=H(0,\bar b)-\int_0^x h(y)W^{(\theta)}(y)\der y>0.
	\end{align*}
	The last inequality uses $h<0$ on $(0,x)$ and the positivity of $W^{(\theta)}$ on $(0,\infty)$. Hence $H(x,\bar b)>0$ also for $0<x<\underline a_1$.
\end{proof}

	\begin{lema}\label{b_{2}}
	Assume that $m(0+)>1$. Let $a_{2}>0$ be the unique point such that $g_{1}(a_{2})=0$. There exists a unique $b_{2}\in(\overline{a}_{1},a_{2}]$ such that
	\begin{equation}\label{eq8}
	v^{\bar{b}\,\prime}(0+)<1\ \text{if}\  \bar{b}\in(0,b_{2}),\quad  v^{\bar{b}\,\prime}(0+)=1\ \text{if}\ \bar{b}=b_{2},\quad \text{and}\quad v^{\bar{b}\,\prime}(0+)\geq1\   \text{if}\ \bar{b}\geq b_{2}.
	\end{equation}
	\end{lema}

	\begin{proof}
	To verify \eqref{eq8}, we first study the function $g_{3}$ defined by
	\begin{align*}
		g_{3}(b)\eqdef H(0,b)=\int_0^bh(y)W^{(\theta)}(y)\der y,\qquad b>0.
	\end{align*}
	By \eqref{v^{b}_prime} and the continuity of $H$, $v^{\bar b\,\prime}(0+)= 1+\theta g_3(\bar b)$. Moreover, $g_{3}'(b+)=h(b)W^{(\theta)}(b)$. Thus, by Remark \ref{remark_w2} and the fact that $W^{(\theta)}>0$ on $(0,\infty)$, the function $g_{3}$ is strictly decreasing on $(0,\underline{a}_1)$, constant on $[\underline{a}_{1},\overline{a}_{1}]$, and strictly increasing on $(\overline{a}_1,\infty)$. Hence, $g_{3}$ attains its minimum throughout $[\underline{a}_1,\overline{a}_{1}]$. It also satisfies
	\begin{equation*}
		\lim_{b\downarrow0}g_{3}(b)=0\quad\text{and}\quad \lim_{b\uparrow\infty}g_{3}(b)=\infty.
	\end{equation*}
	It follows that there exists a unique $b_{2}>\overline{a}_{1}$ such that $g_{3}(b_{2})=g_{3}(0+)=0$, with $g_{3}(b)<0$ for $b\in(0,b_{2})$. We next show that $b_{2}\leq a_{2}$. Recall that $a_{2}>\overline{a}_{1}$ and $g_{1}(a_{2})=0$. By the scale-function monotonicity recorded in Remark \ref{Rem1}, $Z^{(\theta)}/W^{(\theta)}$ is non-increasing on $(0,\infty)$. Combining this property with $1-m<0$ on $(0,\underline{a}_{1})$ and $1-m>0$ on $(\overline{a}_{1},b_{2})$ yields
\begin{align}\label{eq11}
	g_1(b_{2})&=\int_0^{b_{2}}h(y)W^{(\theta)}(y)\frac{Z^{(\theta)}(y)}{W^{(\theta)}(y)}\der y\leq\frac{Z^{(\theta)}(\overline{a}_1)}{W^{(\theta)}(\overline{a}_1)}\int_0^{b_{2}}h(y)W^{(\theta)}(y)\der y=\frac{Z^{(\theta)}(\overline{a}_1)}{W^{(\theta)}(\overline{a}_1)}g_{3}(b_{2})=0.
\end{align}
	Since $g_1$ is strictly increasing on $(\overline{a}_1,\infty)$ and $g_1({a}_2)=0$, it follows  from \eqref{eq11} that $b_{2}\leq a_2$. Hence $b_{2}\in(\overline{a}_1,a_2]$, and the assertions in \eqref{eq8} follow from $v^{\bar{b}\,\prime}(0+)=1+\theta g_{3}(\bar{b})$.
	\end{proof}

\begin{rem}\label{opt2}
Assume that $m(0+)>1$. If $\bar b\geq b_2$, or equivalently $A\geq g_1(b_2)$, Lemmas \ref{barrier-gradient} and \ref{b_{2}} give $v^{\bar b\,\prime}(x)>1$ on $(0,\bar b)$ and $v^{\bar b\,\prime}=1$ on $[\bar b,\infty)$. Lemma \ref{ver1} gives the generator inequality, and \eqref{v^{b}} gives $v^{\bar b}(0+)=S$. Proposition \ref{ver_1.2} therefore implies that $\pi^{\bar b}$ is optimal throughout this regime, including $\bar b=b_2$.

	If, instead, $\bar b\in(\overline a_1,b_2)$, or equivalently $A\in(g_1(\overline a_1),g_1(b_2))$, then Lemma \ref{b_{2}} gives $v^{\bar b\,\prime}(0+)<1$. Hence the gradient condition in \eqref{hjb_{1}} fails in a right neighbourhood of zero.   Choose $0<y<x$ in a neighborhood of zero where $v^{\bar b\,\prime}<1$. Paying $x-y$ immediately and then using $\pi^{\bar b}$ from $y$ is admissible and has value $x-y+v^{\bar b}(y)>v^{\bar b}(x)$. Thus the selected barrier is not optimal for that initial state. This argument alone does not exclude other barrier levels.
\end{rem}	

Combining Remarks \ref{opt1} and \ref{opt2} yields the following summary.

\begin{prop}
	For the parameter regimes in item 1 below, let $\bar{b}$ be defined by \eqref{bar1}. Then the following assertions hold.
	\begin{enumerate}
	\item The barrier strategy $\pi^{\bar{b}}$, with $\bar{b}>0$, is optimal for the problem \eqref{value_dividend} if one of the following holds:
	\begin{enumerate}
		\item $  m(0+)\leq 1$ and $A>0$;
		\item  $  m(0+)> 1$ and $A\geq g_{1}(b_{2})$.
	\end{enumerate}	
	\item If $  m(0+)\leq 1$ and $A\leq0$, we set $\bar{b}=0$. In this case, $\pi^{0}$ is an optimal strategy for the problem \eqref{value_dividend}.
	\end{enumerate}
\end{prop}

\subsubsection{Optimality of the two-threshold liquidation-barrier strategy}	

When $m(0+)>1$ and $A\in(g_1(\overline a_1),g_1(b_{2}))$, Remark \ref{opt2} shows that the selected positive one-barrier candidate fails the dividend gradient constraint. For $A\leq g_1(\overline a_1)$, a positive solution of the barrier equation need not exist. We therefore consider the two-threshold liquidation-barrier strategy defined in \eqref{r2.1}. Under this strategy, all surplus is paid out and the company is liquidated whenever the surplus is at or below $a$; no dividends are paid while the surplus lies in $(a,b)$; and any excess above $b$ is paid immediately as dividends.

Let $v^{a,b}$ be the expected NPV defined in \eqref{v_ab}, where $0<a<b$. Then
\begin{align}\label{e2}
	v^{a,b}(x)=
	\begin{cases}
	x+S& \text{if}\ x\in[0, a],\\
	x-b+v^{a,b}(b)&\text{if}\   x\in(b,\infty).
	\end{cases}
\end{align}
For $a<x\leq b$, the duality and resolvent argument used in the proof of Proposition \ref{vf1}, applied on the shifted interval of length $b-a$ with running reward $u\mapsto w(a+u)$ and terminal payoff $a+S$, gives
\begin{align}\label{v_ab_liq}
	v^{a,b}(x)
	&=-\kappa^{(\theta)}(b-x)
	+\frac{Z^{(\theta)}(b-x)}{Z^{(\theta)}(b-a)}G(a,b)+\frac{r}{\theta}w(x)+\int_x^b m(y)Z^{(\theta)}(y-x)\der y,
\end{align}
where
\begin{align}\label{G_ab}
	G(a,b)&\eqdef\kappa^{(\theta)}(b-a)+a+S-\frac{r}{\theta}w(a)-\int_a^b m(y)Z^{(\theta)}(y-a)\der y\notag\\
	&=a-A-\frac{r}{\theta}[w(a)-w(0)]+\int_a^b h(y)Z^{(\theta)}(y-a)\der y.
\end{align}
A complete derivation is provided in Appendix \ref{two-threshold-value}.

From \eqref{e2}--\eqref{G_ab}, we obtain that $v^{a,b}$ is continuous at both thresholds $a$ and $b$, and hence on $[0,\infty)$ for every $0<a<b$. The left- and right-hand derivatives of $v^{a,b}$ need not coincide at $a$. At $b$, they always coincide when $X$ has unbounded variation, since $W^{(\theta)}(0)=0$, whereas in the bounded-variation case they coincide if and only if $G(a,b)=0$. When $\sigma>0$, differentiating \eqref{v_ab_liq} also shows that $G(a,b)=0$ is equivalent to matching the second derivatives at $b$, since $W^{(\theta)\prime}(0+)=2/\sigma^2$. We select the interior thresholds by setting $G(a^*,b^*)=0$ and imposing smooth fit at the lower threshold $a^*$
\begin{align}\label{system_ab_1}
	G(a^*,b^*)=0,\quad\text{and}\quad v^{a^{*},b^{*}\,\prime}(a^{*}+)=1.
\end{align}
Given $G(a^*,b^*)=0$, the second condition is equivalent to
\begin{align}\label{system_ab_2}
	\int_{a^*}^{b^*}
	h(y)W^{(\theta)}(y-a^*)\der y=0.
\end{align}

For the remainder of this subsection assume $m(0+)>1$. Define
\begin{equation}\label{eq13.1}
	A_1\eqdef\int_0^{\underline{a}_1}h(y)\der y<0.
\end{equation}
We now consider the parameter regime $A\in(A_1,g_1(b_2))$. By Remark \ref{remark_w2}, the condition in \eqref{system_ab_2} implies either $a^*<\underline{a}_1\leq\overline{a}_1<b^*$
or $[a^*,b^*]\subseteq[\underline{a}_1,\overline{a}_1]$. We show that the second alternative is impossible in this regime. Indeed, if $[a^*,b^*]\subseteq[\underline{a}_1,\overline{a}_1]$, then $h=0$ on $(a^*,b^*)$ and
\[
a^*-\frac r\theta[w(a^*)-w(0)]=\int_0^{a^*}h(y)\der y=A_1.
\]
Consequently, $G(a^*,b^*)=A_1-A<0$, because $A>A_1$. This contradicts the first condition in \eqref{system_ab_1}. Therefore, every solution of \eqref{system_ab_1}--\eqref{system_ab_2} in the regime $A\in(A_1,g_1(b_2))$ must satisfy $a^*<\underline{a}_1\leq\overline{a}_1<b^*$.

Observe that 
\begin{align*}
	g_{1}(\underline{a}_{1})&=\int_{0}^{\underline{a}_{1}}h(y)Z^{(\theta)}(y)\der y<A_{1}.
\end{align*}
On the other hand, since $\overline{W}^{(\theta)}/W^{(\theta)}$ is non-decreasing on $(0,\infty)$  by Lemma~1 in \cite{APP2007}, while $1-m(y)<0$ on $(0,\underline{a}_{1})$ and $1-m(y)>0$ on $(\overline{a}_{1},b_{2})$, we obtain
\begin{align*}
	g_{1}(b_{2})-A_{1}&=\theta\int_{0}^{\overline{a}_{1}}h(y)\overline{W}^{(\theta)}(y)\der y+\int_{\overline{a}_{1}}^{b_{2}}h(y)Z^{(\theta)}(y)\der y\\
	&>\theta\int_{0}^{\overline{a}_{1}}h(y)\overline{W}^{(\theta)}(y)\der y+\theta\int_{\overline{a}_{1}}^{b_{2}}h(y)\overline{W}^{(\theta)}(y)\der y\\
	&\geq\frac{\theta\overline{W}^{(\theta)}(\overline{a}_{1})}{W^{(\theta)}(\overline{a}_{1})}g_{3}(b_{2})=0.
\end{align*}
Therefore, $A_{1}\in(g_{1}(\overline{a}_{1}),g_{1}(b_{2}))$.

\begin{prop}[Existence and uniqueness of the pair $(a^{*},b^{*})$]\label{pro_a_b} 
	Let $b_{2}$ and $A_{1}$ be as in Lemma \ref{b_{2}} and \eqref{eq13.1}, respectively. If $A\in(A_{1},g_{1}(b_{2}))$, there exists a unique pair $(a^{*},b^{*})$ such that $0<a^{*}<\underline{a}_1\leq\overline{a}_{1}<b^{*}$ and \eqref{system_ab_1} holds.
\end{prop}

\begin{proof}
Assume that $A\in(A_{1},g_{1}(b_{2}))$ and use $H$ as defined in \eqref{gradient-integral}.
	For each fixed $a\in(0,\underline{a}_{1})$, the mapping $b\mapsto H(a,b)$ is continuous on $b>a$ and has right derivative
	$\frac{\partial^+}{\partial b}H(a,b)=h(b)W^{(\theta)}(b-a)$. By Remark \ref{remark_w2} and since $W^{(\theta)}(b-a)>0$ for $b>a$, the mapping $b\mapsto H(a,b)$ is strictly decreasing on $(a,\underline{a}_1)$, is constant on $[\underline{a}_{1},\overline{a}_{1}]$, and strictly increasing on $(\overline{a}_1,\infty)$. Hence it attains its  minimum on $[\underline{a}_1,\overline{a}_{1}]$. Moreover,
	$H(a,a+)=0$ and $H(a,\infty)=\infty$. 
	
	Since $H(a,b)<0$ for $b\in(a,\underline{a}_1)$, for each $a\in(0,\underline{a}_{1})$ there exists a unique $b(a)>\overline{a}_{1}$ such that $H(a,b(a))=0$. The mapping $a\mapsto b(a)$ satisfies
	\begin{equation}\label{eq9}
		b(0+)=b_{2}\quad\text{and}\quad b(\underline{a}_{1}-)=\overline{a}_{1},
	\end{equation}
	where $b_{2}$ is as in Lemma \ref{b_{2}}.  We first fix $a=0$. By the proof of Lemma~\ref{b_{2}}, the function $b\mapsto H(0,b)=g_3(b)$ is strictly increasing on $(\overline{a}_1,\infty)$ and vanishes at $b_2$. Therefore, for any  $0<\varepsilon<b_2-\overline{a}_1$, $H(0,b_2-\varepsilon)<0<H(0,b_2+\varepsilon).$ Keeping $b_2-\varepsilon$ and $b_2+\varepsilon$ fixed, continuity in the first argument gives $H(a,b_2-\varepsilon)<0<H(a,b_2+\varepsilon)$ for all sufficiently small $a>0$. For each such $a$, the function  $b\mapsto H(a,b)$ is strictly increasing on $(\overline{a}_1,\infty)$ and satisfies $H(a,b(a))=0$. Hence $b_2-\varepsilon<b(a)<b_2+\varepsilon$. Since $\varepsilon$ can be arbitrarily small, $b(a)\to b_2$ as $a\downarrow0$. For any fixed $b>\overline a_1$, $H(\underline a_1,b)>0$. Joint continuity therefore gives $H(a,b)>0$ for $a$ sufficiently close to $\underline a_1$, and hence $\overline a_1<b(a)<b$. This proves the second limit. We next prove that $a\mapsto b(a)$ is strictly decreasing on $(0,\underline{a}_{1})$. Let $0<a<t<\underline{a}_{1}$. Since $H(a,b(a))=0$,
	\begin{equation}\label{eq5}
		\int_{t}^{b(a)}h(y)W^{(\theta)}(y-a)\der y= -\int_{a}^{t}h(y)W^{(\theta)}(y-a)\der y>0,
	\end{equation}
	because $h<0$ on $(a,t)$. Moreover, the mapping $y\mapsto\varrho_{a,t}(y)\eqdef\frac{W^{(\theta)}(y-t)}{W^{(\theta)}(y-a)}$ is non-decreasing on $(t,\infty)$ because $W^{(\theta)\prime}/W^{(\theta)}$ is non-increasing. Together with \eqref{eq5}, this yields
	\begin{align}\label{eq13.3}
		H(t,b(a))&=\int_{t}^{b(a)}h(y)W^{(\theta)}(y-a)\varrho_{a,t}(y)\der y\notag\\
		&\geq\varrho_{a,t}(\overline{a}_{1})\int_{t}^{b(a)}h(y)W^{(\theta)}(y-a)\der y=-\varrho_{a,t}(\overline{a}_{1})\int_{a}^{t}h(y)W^{(\theta)}(y-a)\der y>0.
	\end{align}
	Since $H(t,b(t))=0$ and $b\mapsto H(t,b)$ is strictly increasing on $(\overline a_1,\infty)$, it follows that $b(a)>b(t)$. Hence $a\mapsto b(a)$ is strictly decreasing.
	
For each fixed $a\in(0,\underline{a}_{1})$, the mapping $b\mapsto G(a,b)$ is strictly increasing on $(\overline{a}_{1},\infty)$ by \eqref{G_ab} and the positivity of $h$ there. Its right derivative is
\begin{equation*}
	\frac{\partial^+}{\partial b}G(a,b)=h(b)Z^{(\theta)}(b-a)>0,\quad b>\overline{a}_{1}.
\end{equation*}
Thus, for $0<a<t<\underline a_1$, the strict monotonicity of $b(\cdot)$ gives
\begin{equation}\label{eq15}
G(t,b(t))<G(t,b(a)).  
\end{equation}
Repeating the argument in \eqref{eq13.3} shows that $H(s,b(a))>0$ for every $s\in(a,t]$. For fixed $b$, the expression in \eqref{G_ab} is locally absolutely continuous in $a$ on $(0,b)$ and its derivative is $-\theta H(a,b)$ almost everywhere. It follows that
\begin{equation*}
G(t,b(a))-G(a,b(a))=-\theta\int_a^t H(s,b(a))\der s<0.
\end{equation*}
Combining this inequality with \eqref{eq15} gives $G(t,b(t))<G(a,b(a))$. Hence, $a\mapsto G(a,b(a))$ is strictly decreasing on $(0,\underline a_1)$. The joint continuity of $H$, together with the uniqueness and strict crossing of its zero on $(\overline a_1,\infty)$, implies that $a\mapsto b(a)$ is continuous. Therefore, $a\mapsto G(a,b(a))$ is also continuous. By continuity of \(w\) and dominated convergence in the integral in \(\eqref{G_ab}\), \(G\) is jointly continuous for \(0\leq a\leq b\). The endpoint limits of \(b(a)\) in \(\eqref{eq9}\) therefore give
\begin{align}\label{eq13} 
	\begin{split} 
		\lim_{a\downarrow0}G(a,b(a))&=G(0,b_{2})=g_{1}(b_{2})-A>0,\\ \lim_{a\uparrow\underline a_1}G(a,b(a))&=G(\underline{a}_{1},\overline{a}_{1})=\underline{a}_{1}-A-\frac{r}{\theta}[w(\underline{a}_{1})-w(0)]=-A+A_{1}<0. \end{split}
	\end{align} 
	It follows that there exists a unique $\overline{a}\in(0,\underline{a}_{1})$ such that $G(\overline{a},b(\overline{a}))=0$. Setting $a^{*}=\overline{a}$ and $b^{*}=b(\overline{a})$ yields the unique pair satisfying \eqref{system_ab_1}.
\end{proof}

\begin{lema}[Generator inequality below the liquidation threshold]\label{lower-interface}
 Let $0<a<\underline a_1\leq\overline a_1<b$ satisfy $G(a,b)=H(a,b)=0$, and assume that $H(x,b)>0$ for $a<x<b$. Then $v^{a,b}$ has at most linear growth, is sufficiently smooth in the sense of Proposition \ref{ver_1.2}, and
\begin{equation}\label{lower-generator-ineq}
\mathcal H_{v^{a,b}}(x)<0,\qquad 0<x<a.
\end{equation}
Moreover, if $\sigma>0$, then
\begin{equation}\label{lower-interface-identity}
\mathcal H_{v^{a,b}}(a-)
=\mathcal H_{v^{a,b}}(a+)-\frac{\sigma^2}{2}v^{a,b\,\prime\prime}(a+)
=-\frac{\sigma^2}{2}v^{a,b\,\prime\prime}(a+)\leq0.
\end{equation}
When $\sigma=0$, the diffusion term is absent, and hence $\mathcal H_{v^{a,b}}(a-)=\mathcal H_{v^{a,b}}(a+)=0$.
\end{lema}

\begin{proof}
	Write $D(y)=v^{a,b}(y)-(y+S)$. By \eqref{e2}, $D=0$ on $[0,a]$ and $D$ is constant on $[b,\infty)$. From $G(a,b)=0$ and \eqref{v_ab_liq},
	\begin{equation}\label{two-threshold-derivative}
		v^{a,b\,\prime}(x)=1+\theta H(x,b),\qquad a<x<b.
	\end{equation}
	The values in \eqref{e2} and \eqref{v_ab_liq} match at $a$ and $b$. Since $H(a,b)=H(b,b)=0$, the derivatives also match at both thresholds. Thus $D\in\hol^1(0,\infty)$, $D(a)=D'(a)=0$, and $D'=\theta H(\cdot,b)>0$ on $(a,b)$, with $D'=0$ outside $(a,b)$. In particular, $D$ is bounded and nondecreasing, and $v^{a,b}$ has at most linear growth.
	
	Let $M=\sup_{y\in[a,b]}|h(y)|<\infty$. For $a\leq x<t\leq b$, splitting the integral for $H(x,b)$ at $t$ and using the monotonicity of $W^{(\theta)}$ gives
	\begin{align*}
		|H(x,b)-H(t,b)|
		&\leq M\left[
		\int_x^t W^{(\theta)}(y-x)\der y
		+\int_t^b\bigl(W^{(\theta)}(y-x)-W^{(\theta)}(y-t)\bigr)\der y
		\right]\\
		&=M\int_{b-t}^{b-x}W^{(\theta)}(u)\der u
		\leq M W^{(\theta)}(b-a)(t-x).
	\end{align*}
	Thus $H(\cdot,b)$ is Lipschitz on $[a,b]$. By \eqref{two-threshold-derivative} and $H(a,b)=H(b,b)=0$, $D'$ is Lipschitz on $(0,\infty)$.
	
	If $\sigma>0$, then $W^{(\theta)}(0)=0$. Using $W^{(\theta)}(u)=\int_0^u W^{(\theta)\prime}(s)\der s$ and Fubini's theorem in \eqref{two-threshold-derivative} gives, for a.e. $x\in(a,b)$,
	\begin{equation}\label{H-spatial-derivative}
		v^{a,b\,\prime\prime}(x)
		=-\theta\int_0^{b-x}h(x+u)W^{(\theta)\prime}(u)\der u.
	\end{equation}
	Since $h$ is bounded and monotone and $W^{(\theta)\prime}$ is integrable on $(0,b-a)$, dominated convergence gives continuity of the right-hand side on $(a,b)$. As $v^{a,b\,\prime}$ is Lipschitz, the right-hand side is the classical second derivative there. The same argument gives the one-sided limits
	\[
	v^{a,b\,\prime\prime}(a+)
	=-\theta\int_0^{b-a}h(a+u)W^{(\theta)\prime}(u)\der u,
	\qquad
	v^{a,b\,\prime\prime}(b-)=0.
	\]
	The second derivatives match at $b$, so $v^{a,b}$ is $\hol^2$ across $b$.
	
	By $G(a,b)=0$ and \eqref{v_ab_liq}, $v^{a,b}$ agrees on $(a,b)$ with the barrier profile in \eqref{barrier-profile-for-generator} evaluated at level $b$. The agreement extends to $b$ by continuity and to $(b,\infty)$ by the affine continuation of slope one in \eqref{e2}. For $x\in(a,b)$, the generator depends only on the local derivatives at $x$ and on the values at $x+z$ for $z>0$.  The identities in \eqref{barrier-generator-identities} hold for the explicit barrier profile at any positive level. Applying them at level $b$ gives $\mathcal H_{v^{a,b}}(x)=0$ for $a<x<b$.
	
	By the L\'evy--Khintchine formula and Assumption~\ref{asm_1}, the generator applied to the affine function $x\mapsto x+S$ is $-c+\int_{[1,\infty)}z\,\nu(\der z)=-\psi'(0+)$. Since $D$ vanishes on $[0,a]$, for $0<x<a$ we have
	\[
	\mathcal H_{v^{a,b}}(x)
	=-\psi'(0+)-\theta(x+S)+rw(x)+I(x),
	\qquad
	I(x)\eqdef\int_{(0,\infty)}D(x+z)\nu(\der z).
	\]
	The integral is finite because $D$ is bounded and $D(x+z)=0$ for $0<z\leq a-x$. Since $D$ is nondecreasing, so is $I$. For $0<x_1<x_2<a$, we therefore have
	\begin{equation}\label{H-lower-derivative}
		\mathcal H_{v^{a,b}}(x_2)-\mathcal H_{v^{a,b}}(x_1)
		=-\theta\int_{x_1}^{x_2}h(y)\der y+I(x_2)-I(x_1)>0,
	\end{equation}
	because $h<0$ on $(0,a)$.
	
	To compare the one-sided limits at $a$, consider the jump integral
	\[
	\mathcal JD(x)=\int_{(0,\infty)}
	\bigl[D(x+z)-D(x)-zD'(x)\uno_{\{0<z<1\}}\bigr]\nu(\der z).
	\]
	Since $D'$ is Lipschitz, the compensated increment for $0<z<1$ is bounded in absolute value by $Cz^2$ for some $C<\infty$, uniformly in $x>0$. For $z\geq1$, the increment is bounded by $2\sup_{y\geq0}|D(y)|$. These bounds are integrable against $\nu$, and continuity of $D$ and $D'$ gives pointwise convergence of the integrand as $x\to a$. Thus $\mathcal JD$ is continuous at $a$ by dominated convergence.
	
	Since $\mathcal H_{v^{a,b}}=0$ on $(a,b)$, we have $\mathcal H_{v^{a,b}}(a+)=0$. All terms other than the diffusion term are continuous at $a$. Thus, if $\sigma=0$, then $\mathcal H_{v^{a,b}}(a-)=0$. If $\sigma>0$, then $v^{a,b\,\prime\prime}(a-)=0$ and $v^{a,b\,\prime\prime}(a+)\geq0$, since $D'(a)=0$ and $D'>0$ on $(a,b)$. Hence
	\[
	\mathcal H_{v^{a,b}}(a-)
	=-\frac{\sigma^2}{2}v^{a,b\,\prime\prime}(a+)\leq0,
	\]
	which gives \eqref{lower-interface-identity}. In either case, strict increase on $(0,a)$ by \eqref{H-lower-derivative} yields $\mathcal H_{v^{a,b}}(x)<0$ for $0<x<a$, proving \eqref{lower-generator-ineq}.
\end{proof}

\begin{prop}\label{pro2}
	Assume that $m(0+)>1$ and $A\in(A_{1},g_{1}(b_{2}))$. Let $(a^{*},b^{*})$ be the pair given by Proposition \ref{pro_a_b}. Then the two-threshold liquidation-barrier strategy $\pi^{a^{*},b^{*}}$ is optimal for \eqref{value_dividend}.
\end{prop}

\begin{proof}
	Since $G(a^{*},b^{*})=0$, for $x\in(a^{*},b^{*})$ we obtain
	\begin{equation*}
		v^{a^{*},b^{*}\prime}(x)=1+\theta H(x,b^{*}).
	\end{equation*}
	For $x\in(a^*,\underline a_1)$, inequality \eqref{eq13.3}, with $a=a^*$ and $t=x$, gives $H(x,b^*)>0$. If
	$x\in[\underline a_1,\overline a_1]$, then $h=0$ on the remainder of this interval and
	\[
	H(x,b^*)=\int_{\overline a_1}^{b^*}
	h(y)W^{(\theta)}(y-x)\der y>0.
	\]
	Finally, if $x\in(\overline a_1,b^*)$, the integrand in $H(x,b^*)$ is strictly positive. Hence $H(x,b^*)>0$ throughout $(a^*,b^*)$ and
	\[
	v^{a^*,b^*\,\prime}(x)>1,\qquad a^*<x<b^*.
	\]
	By \eqref{e2}, $v^{a^*,b^*\,\prime}=1$ on $(0,a^*)\cup(b^*,\infty)$. Thus the gradient inequality holds globally.
	
	Lemma \ref{lower-interface} and its proof give the required regularity, $\mathcal H_{v^{a^{*},b^{*}}}=0$ on $(a^*,b^*)$, and $\mathcal H_{v^{a^{*},b^{*}}}<0$ on $(0,a^*)$. At $a^*$ the drift term and the jump integral in the generator are continuous. Hence $\mathcal H_{v^{a^{*},b^{*}}}(a^*)=0$ if $\sigma=0$. If $\sigma>0$ and $v^{a^{*},b^{*}\prime\prime}$ is continuous at $a^*$, the same equality follows by continuity from the right. Otherwise $a^*$ is included in the exceptional set of Proposition \ref{ver_1.2}.

	For $x\geq b^*$, we have $(v^{a^*,b^*})'(x)=1$ and, when $\sigma>0$, $(v^{a^*,b^*})''(x)=0$. Since
	$v^{a^*,b^*}(x+z)-v^{a^*,b^*}(x)=z$ for every $z>0$, the calculation in the proof of Lemma~\ref{ver1} gives $\mathcal L v^{a^*,b^*}(x)=-\psi'(0+)$. Substituting $v^{a^*,b^*}(b^*)=-\frac{\psi'(0+)}{\theta}+\frac r\theta w(b^*)$  into the definition of $\mathcal H_{v^{a^*,b^*}}$ gives $\mathcal H_{v^{a^*,b^*}}(b^*)=0$. For $x>b^*$, the affine formula in \eqref{e2} yields
	\[
	\begin{aligned}
		\mathcal H_{v^{a^*,b^*}}(x)
		&=\mathcal H_{v^{a^*,b^*}}(b^*)-\theta(x-b^*)+r[w(x)-w(b^*)]=-\theta\int_{b^*}^{x}h(y)\der y<0.
	\end{aligned}
	\]
	The strict inequality follows from $b^*>\overline a_1$ and $h(y)=1-m(y)>0$ for $y>\overline a_1$ by Remark~\ref{remark_w2}. Finally, \eqref{e2} gives $v^{a^*,b^*}(0+)=S$. Proposition~\ref{ver_1.2} therefore shows that $\pi^{a^*,b^*}$ is optimal for \eqref{value_dividend}.
\end{proof}

\begin{prop}[Degenerate liquidation case]\label{pro_liq}
	Assume that $m(0+)>1$ and $A\leq A_{1}$. Let $\bar\pi$ be the strategy that pays the entire initial surplus immediately and liquidates the company. Then
	\begin{equation*}
		v^{\bar\pi}(x)=x+S,\qquad x\geq0,
	\end{equation*}
	and $\bar\pi$ is optimal for \eqref{value_dividend}.
\end{prop}

\begin{proof}
	We have $v^{\bar\pi\prime}(x)=1$, so the gradient condition in the HJB inequality holds with equality. It remains to verify the generator inequality. Since $v^{\bar\pi}$ is linear, \eqref{generator} and Assumption \ref{asm_1} give
	\begin{equation*}
		\mathcal{H}_{v^{\bar\pi}}(x)=-\psi'(0+)-\theta(x+S)+rw(x).
	\end{equation*}
	Moreover,
	\begin{equation*}
		\frac{\partial^{+}}{\partial x}\mathcal{H}_{v^{\bar\pi}}(x)=rw'_+(x)-\theta
		=-\theta h(x).
	\end{equation*}
	Because $m(0+)>1$, Remark \ref{remark_w2} gives $\underline{a}_1>0$. Thus, $\mathcal{H}_{v^{\bar{\pi}}}$ is increasing on $(0,\underline{a}_1)$, constant on $[\underline{a}_1,\overline{a}_{1}]$, and decreasing on $(\overline{a}_1,\infty)$. Its maximum is therefore attained throughout $[\underline{a}_1,\overline{a}_{1}]$. Using the definitions of $A$ and $A_1$,
	\begin{equation*}
		\mathcal{H}_{v^{\bar\pi}}(\underline{a}_1)
		=\mathcal{H}_{v^{\bar\pi}}(0+)+\theta\int_0^{\underline a_1}
		\left(\frac r\theta w'_+(y)-1\right)\der y
		=\theta A-\theta A_1
		=\theta(A-A_1)\leq0.
	\end{equation*}
	Hence, $\mathcal{H}_{v^{\bar\pi}}(x)\leq0$ for every $x>0$. Since also $v^{\bar\pi}(0+)=S$, Proposition \ref{ver_1.2} implies that $V_{\mathcal D}=v^{\bar\pi}$ and that $\bar\pi$ is optimal.
\end{proof}

\begin{rem}
	\label{liquidation-boundary}

	Assume that $m(0+)>1$ and $A\in(A_1,g_1(b_2))$. Keep the law of $X$, $q$, $r$, and $w$ fixed, and vary $A$ through $S$. Since $b(a)$ is determined by $H(a,b(a))=0$, it is independent of $A$. By \eqref{G_ab}, the function $a\mapsto G(a,b(a))+A$ is also independent of $A$, and it is strictly decreasing in $(0,\underline{a}_1)$  by the proof of Proposition~\ref{pro_a_b}. Adding $A$ to the two limits in \eqref{eq13} gives $g_1(b_2)$ as $a\downarrow0$ and $A_1$ as $a\uparrow\underline a_1$. Since $a^*$ is the point where this function takes the value $A$, we have $a^*\downarrow0$ as $A\uparrow g_1(b_2)$ and $a^*\uparrow\underline a_1$ as $A\downarrow A_1$. Since $b^*=b(a^*)$ and $b(a)$ is strictly decreasing in $(0,\underline{a}_1)$, \eqref{eq9} gives $b^*\uparrow b_2$ and $b^*\downarrow\overline a_1$, respectively. As $A\uparrow g_1(b_2)$, the formula for $v^{a^*,b^*}(x)$ in \eqref{v_ab_liq}, with $G(a^*,b^*)=0$, converges to the barrier formula in \eqref{v^{b}} evaluated at $b=b_2$ and $A=g_1(b_2)$, for every fixed $0<x<b_2$. At $x=0$ and for $x\geq b_2$, the same pointwise convergence follows from the affine pieces in \eqref{e2}.
	
	Let $S_1=(r/\theta)w(0)-\psi'(0+)/\theta-A_1$. Integrating \eqref{two-threshold-derivative} and using \eqref{e2}, we obtain, for every $x\geq0$,
	\begin{equation*}
		v^{a^*,b^*}(x)-(x+S)=\theta\int_{a^*}^{(x\vee a^*)\wedge b^*}H(y,b^*)\der y.
	\end{equation*}
	 As $A\downarrow A_1$, the integral tends to zero by dominated convergence, since $H(y,\overline a_1)=0$ for $y\in[\underline a_1,\overline a_1]$. Since $S\to S_1$, it follows that $v^{a^*,b^*}(x)\to x+S_1$.
	
	Suppose that $\underline a_1<\overline a_1$ and $A=A_1$. For $x\in(\underline a_1,\overline a_1)$, consider the strategy that pays no dividends until the first exit $\rho$ from this interval  and, on $\{\rho<\infty\}$, pays the entire surplus $X_\rho$, including any overshoot.  This payment is admissible by \eqref{admissibility}, and regularity of zero for $(-\infty,0)$ implies that ruin occurs at liquidation. For $\ell(x)=x+S_1$, we have $[\mathcal L-\theta]\ell+rw=0$ on $(\underline a_1,\overline a_1)$.  By the first-moment assumption, $M_s=X_s-X_0+\psi'(0+)s$ is a martingale. Integration by parts for $\expo^{-\theta s}\ell(X_s)$ up to $t\wedge\rho$ gives the discounted martingale integral $\int_0^{t\wedge\rho}\expo^{-\theta s}\der M_s$. This integral has mean zero by optional sampling, since the deterministic discount is continuously differentiable and the stopping time is bounded by $t$. Taking expectations gives
	\begin{equation*}
		x+S_1=\E_x\!\left[\int_0^{t\wedge\rho}\expo^{-\theta s}rw(X_s)\der s+\expo^{-\theta(t\wedge\rho)}(X_{t\wedge\rho}+S_1)\right].
	\end{equation*}
	As $t\to\infty$, dominated convergence applies to the running payoff because $w$ is bounded before exit and the discount is integrable. The terminal term on $\{\rho>t\}$ vanishes in expectation because $X_t$ is bounded on that event. On $\{\rho\leq t\}$, monotone convergence applies to the nonnegative discounted exit surplus and dominated convergence applies to the discounted $S_1$ term. Thus waiting until exit and liquidating immediately both attain $x+S_1$, which is optimal by Proposition~\ref{pro_liq}.
\end{rem}

\begin{rem}
	When $m(0+)\leq1$ and $A\leq0$, immediate liquidation is optimal by Remark~\ref{opt1}. Suppose now that $A=0$ and $m=1$ on $(0,d)$ for some $d>0$. Fix $b\in(0,d]$ and consider the barrier strategy $\pi^b$ defined in \eqref{r1.1}--\eqref{r1.2}. Since $g_1(b)=A=0$, \eqref{v^{b}_prime} gives $v^{b\,\prime}(x)=Z^{(\theta)}(b-x)-\theta\int_x^b W^{(\theta)}(y-x)\der y=1$ for $0<x<b$. Evaluating \eqref{v^{b}} at zero gives $v^b(0)=S$, so $v^b(x)=x+S$ for $0\leq x\leq b$. The affine formula above $b$ in \eqref{v^{b}} extends this identity to all $x\geq0$.
	
	Thus $v^b$ is affine and the gradient constraint holds with equality for all $x>0$. Applying the generator to this affine function gives $\mathcal L v^b(x)=-\psi'(0+)$, so
	\begin{equation*}
		\begin{aligned}
			\mathcal H_{v^b}(x)
			&=-\psi'(0+)-\theta(x+S)+rw(x)\\
			&=\theta A-\theta\int_0^x h(y)\der y
			=-\theta\int_0^x h(y)\der y,\qquad x>0.
		\end{aligned}
	\end{equation*}
	Since $m$ is nonincreasing and $m(0+)\leq1$, we have $h=1-m\geq0$ on $(0,\infty)$. Hence $\mathcal H_{v^b}(x)\leq0$ for every $x>0$, with equality on $(0,d]$ because $h=0$ on $(0,d)$. In particular, both terms in the HJB equation vanish on $(0,b)$, where $\pi^b$ pays no dividends. Since $v^b(0+)=S$, Proposition~\ref{ver_1.2} shows that $\pi^b$ is optimal for every $b\in(0,d]$. Thus immediate liquidation and all these positive-barrier strategies are optimal, and their expected net present values coincide with the value function $V_{\mathcal D}(x)=x+S$ for every $x\geq0$. 
	
	When $m(0+)>1$ and $A\leq A_1$, immediate liquidation is optimal by Proposition~\ref{pro_liq}. At $A=A_1$, if $\underline a_1<\overline a_1$ and $x\in(\underline a_1,\overline a_1)$, the strategy described in Remark~\ref{liquidation-boundary} that waits until the first exit from $(\underline a_1,\overline a_1)$ and then liquidates is also optimal.
\end{rem}



\section*{Funding}
Harold A. Moreno-Franco   was supported by project HSE-BR-2025-39, implemented as part of the Basic
Research Program at HSE University.

\section*{Declaration of competing interest}

The authors declare that they have no known competing financial interests or personal relationships that could have appeared to influence the work reported in this paper.

\appendix

\section{Proof of Proposition \ref{ver_1.2}}\label{A1}

\begin{proof}[Proof of Proposition~\ref{ver_1.2}]
	By the definition of $V_{\mathcal D}$ in \eqref{value_dividend}, $v^{\pi^*}(x)\leq V_{\mathcal D}(x)$ for $x\geq0$. We prove the reverse inequality. Fix an arbitrary $\pi\in\mathcal D$.
	
	On $\{U_0^\pi=0\}$, the initial dividend is $L_0^\pi=x$. Since $L^\pi$ is nondecreasing, $U_s^\pi\leq X_s-X_0$ for $s\geq0$. Regularity of zero for $(-\infty,0)$ for the process $X$ therefore gives $\tau^\pi=0$ almost surely on this event. In particular, if $x=0$, \eqref{admissibility} forces $L_0^\pi=0$, and every admissible strategy has expected NPV $S$. Together with the boundary condition in \eqref{hjb_{1}}, this gives
	\begin{equation}\label{eq2}
		v^{\pi^*}(0)=S=v^{\pi^*}(0+).
	\end{equation}
	
	On $\{U_0^\pi=0\}$, the total payoff is $x+S$.  The gradient constraint and \eqref{eq2} give $v^{\pi^*}(x)\geq x+S$, so the bound already holds on this event.  Define $T_n\eqdef\inf\{s\geq0:U_s^\pi\notin(1/n,n)\}$ and $\widehat T_t^n\eqdef t\wedge\tau^\pi\wedge T_n$. On $\{U_0^\pi>0\}$, the initial surplus $U_0^\pi$ belongs to $(1/n,n)$ for all sufficiently large $n$. For $0<s\leq\widehat T_t^n$, we have $U_{s-}^\pi\in[1/n,n]$ and, since $X$ has no negative jumps, $U_{s-}^\pi+\Delta X_s\geq1/n$. 
	
	We use the change-of-variables formula in the bounded-variation case \cite[Theorem II.31]{Protter2005} and the Meyer--It\^o formula in the unbounded-variation case \cite[Theorem IV.71]{Protter2005}, in which $(v^{\pi^*})'$ is locally absolutely continuous with a locally bounded almost-everywhere derivative. Apply the formula on $(0,\infty)$ to the stopped surplus with any dividend at the positive stopping time $\widehat T_t^n$ omitted, so that its terminal surplus is $U_{\widehat T_t^n-}^\pi+\Delta X_{\widehat T_t^n}$. This process stays in $(0,\infty)$. Restoring the dividend adds its exact increment of $v^{\pi^*}$ to the terminal value. Combining the formula with integration by parts for the discount factor gives
	\begin{align}
		\expo^{-\theta\widehat T_t^n}v^{\pi^*}(U_{\widehat T_t^n}^\pi)
		&=v^{\pi^*}(x-L_0^\pi)
		+\int_0^{\widehat T_t^n}\expo^{-\theta s}
		[(\mathcal L-\theta)v^{\pi^*}](U_{s-}^\pi)\der s
		-\int_0^{\widehat T_t^n}\expo^{-\theta s}
		v^{\pi^*\,\prime}(U_{s-}^\pi)\der L_s^{\pi,c}\notag\\
		&\quad+\sum_{0<s\leq\widehat T_t^n}\expo^{-\theta s}
		\big[v^{\pi^*}(U_{s-}^\pi+\Delta X_s-\Delta L_s^\pi)
		-v^{\pi^*}(U_{s-}^\pi+\Delta X_s)\big]
		+M_{\widehat T_t^n}\notag\\
		&=v^{\pi^*}(x)
		+\int_0^{\widehat T_t^n}\expo^{-\theta s}
		[(\mathcal L-\theta)v^{\pi^*}](U_{s-}^\pi)\der s
		-\int_0^{\widehat T_t^n}\expo^{-\theta s}
		v^{\pi^*\,\prime}(U_{s-}^\pi)\der L_s^{\pi,c}\notag\\
		&\quad+\sum_{0\leq s\leq\widehat T_t^n}\expo^{-\theta s}
		\big[v^{\pi^*}(U_{s-}^\pi+\Delta X_s-\Delta L_s^\pi)
		-v^{\pi^*}(U_{s-}^\pi+\Delta X_s)\big]
		+M_{\widehat T_t^n}.
		\label{eq1}
	\end{align}
	
	In the second equality in \eqref{eq1}, the summand at $s=0$ is $v^{\pi^*}(x-L_0^\pi)-v^{\pi^*}(x)$, since $U_{0-}^\pi=x$ and $\Delta X_0=0$. This also gives \eqref{eq1} when $\widehat T_t^n=0$. Let $B$ be the Brownian motion in the L\'evy--It\^o decomposition of $X$, and let $N$ be the jump measure of $X$ with compensated measure $\widetilde N(\der s,\der z)=N(\der s,\der z)-\der s\,\nu(\der z)$. The martingale term in \eqref{eq1} is
	\begin{align*}
		M_{\widehat T_t^n}
		={}&\sigma\int_0^{\widehat T_t^n}\expo^{-\theta s}
		v^{\pi^*\,\prime}(U_{s-}^\pi)\der B_s\\
		&+\int_{(0,\widehat T_t^n]}\int_{(0,\infty)}\expo^{-\theta s}
		\big[v^{\pi^*}(U_{s-}^\pi+z)-v^{\pi^*}(U_{s-}^\pi)\big]
		\widetilde N(\der s,\der z).
	\end{align*}
	The Brownian integrand is bounded on the stopped interval. For $u\in[1/n,n]$, boundedness of $v^{\pi^*\,\prime}$ on $[1/n,n+1]$ gives $|v^{\pi^*}(u+z)-v^{\pi^*}(u)|\leq C_nz$ for $0<z<1$. Since $\int_{(0,1)}z^2\nu(\der z)<\infty$ and $\widehat T_t^n\leq t$, both the stopped Brownian integral and the stopped small-jump integral are square-integrable. For $z\geq1$, the growth bound on $v^{\pi^*}$ gives $|v^{\pi^*}(u+z)-v^{\pi^*}(u)|\leq K_n(1+z)$ for a finite constant $K_n$. This bound is integrable against $\nu$ on $[1,\infty)$ by Assumption~\ref{asm_1}, so the stopped compensated large-jump integral is integrable and has mean zero. Consequently, $\E_x[M_{\widehat T_t^n}]=0$.
	
	When $\sigma>0$, the continuous quadratic variation of $U^\pi$ satisfies $\der[U^\pi]^c_s=\sigma^2\der s$. Since $\mathcal B_{v^{\pi^*}}$ is finite, the occupation-time formula \cite[Corollary~1 to Theorem IV.70]{Protter2005} gives
	\begin{equation*}
		\int_0^{\widehat T_t^n}\uno_{\mathcal B_{v^{\pi^*}}}(U_{s-}^\pi)\der s=0
		\qquad\text{a.s.}
	\end{equation*}
	Thus the times at which $U_{s-}^\pi$ lies in the exceptional set $\mathcal B_{v^{\pi^*}}$ contribute zero to the time integral in \eqref{eq1}.
	
	For each dividend payment in the sum in \eqref{eq1}, write $y=U_{s-}^\pi+\Delta X_s$ for the surplus available before the payment and $\ell=\Delta L_s^\pi$ for the amount paid. By \eqref{admissibility}, $0\leq\ell\leq y$. Integrating $v^{\pi^*\,\prime}\geq1$ between $y-\ell$ and $y$, and using continuity at zero from \eqref{eq2} when $y-\ell=0$, gives
	\begin{equation}\label{eq3}
		v^{\pi^*}(y-\ell)-v^{\pi^*}(y)\leq-\ell,
		\qquad 0\leq\ell\leq y.
	\end{equation}
	
	Using \eqref{eq3}, the gradient condition for the continuous part of $L^\pi$, the generator inequality in \eqref{hjb_{1}}, and $\E_x[M_{\widehat T_t^n}]=0$, we obtain
	\begin{align}
		v^{\pi^*}(x)\geq\E_x\Bigg[
		&\int_{[0,\widehat T_t^n]}\expo^{-\theta s}\der L_s^\pi
		+r\int_0^{\widehat T_t^n}\expo^{-\theta s}w(U_s^\pi)\der s
		+\expo^{-\theta\widehat T_t^n}v^{\pi^*}(U_{\widehat T_t^n}^\pi)
		\Bigg].
		\label{eq4}
	\end{align}
	
	We now remove the localization in \eqref{eq4}. To recover the dividends and terminal value at $t\wedge\tau^\pi$, we first show that $T_n\uparrow\tau^\pi$ and check what happens to a possible dividend at ruin.
	
	Since the intervals $(1/n,n)$ are nested, $T_n$ is nondecreasing. Let $T=\lim_{n\to\infty}T_n$. We have $T\leq\tau^\pi$. On $\{T<\infty\}$, boundedness of the surplus path on $[0,T]$ rules out upper exits for all sufficiently large $n$.  Thus $0\leq U_{T_n}^\pi\leq1/n$ for those $n$, since $T_n\leq\tau^\pi$ and \eqref{admissibility} gives $U_s^\pi\geq0$ for $s\leq\tau^\pi$. If $T_n=T$ eventually, it follows that $U_T^\pi=0$. If $T_n<T$ for every $n$, then $U_{T-}^\pi=0$ and quasi-left-continuity of $X$ gives $\Delta X_T=0$. Since $T\leq\tau^\pi$, \eqref{admissibility} gives $\Delta L_T^\pi=0$, so $U_T^\pi=0$ also in this case.
	
	On $\{T<\infty\}$, since $U_T^\pi=0$ and $L^\pi$ is nondecreasing, $U_{T+s}^\pi\leq X_{T+s}-X_T$ for $s\geq0$. By the strong Markov property of $X$ and regularity of zero for $(-\infty,0)$, these increments take negative values at arbitrarily small positive times $s$. Hence $\tau^\pi\leq T$ on $\{T<\infty\}$. Together with $T\leq\tau^\pi$, this gives $T=\tau^\pi$ almost surely.
	
	Fix $t<\infty$. On $\{t<\tau^\pi\}$, we have $\widehat T_t^n=t$ for all sufficiently large $n$. On $\{\tau^\pi\leq t\}$, we have $U_{T_n}^\pi\to0=U_{\tau^\pi}^\pi$, so the terminal term converges by \eqref{eq2}. If $T_n=\tau^\pi$ eventually, the dividend at ruin is included for all sufficiently large $n$. Otherwise, $\Delta L_{\tau^\pi}^\pi=0$ by the argument above, and the dividend integral still converges to the integral over $[0,\tau^\pi]$. The running-payoff integral converges because $w$ is bounded along the surplus path up to $t\wedge\tau^\pi$. Thus every term in \eqref{eq4} converges almost surely to its counterpart stopped at $t\wedge\tau^\pi$.
	
	Taking $\ell=y$ in \eqref{eq3} and using \eqref{eq2}, we obtain $v^{\pi^*}(y)\geq S+y$ for $y\geq0$. Since $w$ is increasing and $U_s^\pi\geq0$ before ruin, $w(U_s^\pi)\geq w(0)$. Consequently, the random variables inside the expectation in \eqref{eq4} are bounded below by the constant $(S\wedge0)-\frac r\theta w(0)^-$. Applying Fatou's lemma after adding a deterministic constant, and letting $n\to\infty$ in \eqref{eq4}, we obtain
	\begin{align}
		v^{\pi^*}(x)\geq\E_x\Bigg[
		&\int_{[0,t\wedge\tau^\pi]}\expo^{-\theta s}\der L_s^\pi
		+r\int_0^{t\wedge\tau^\pi}\expo^{-\theta s}w(U_s^\pi)\der s\notag\\
		&+\expo^{-\theta(t\wedge\tau^\pi)}v^{\pi^*}(U_{t\wedge\tau^\pi}^\pi)
		\Bigg].
		\label{eq5.1}
	\end{align}
	
	On $\{\tau^\pi<\infty\}$, the last term in \eqref{eq5.1} converges, as $t\to\infty$, to $\expo^{-\theta\tau^\pi}v^{\pi^*}(U_{\tau^\pi}^\pi)=S\expo^{-\theta\tau^\pi}$. On $\{\tau^\pi=\infty\}$, since $U_t^\pi\geq0$ and $v^{\pi^*}(y)\geq S+y$,
	\begin{equation*}
		\liminf_{t\to\infty}\expo^{-\theta t}v^{\pi^*}(U_t^\pi)
		\geq\lim_{t\to\infty}\expo^{-\theta t}S=0.
	\end{equation*}
	As $t\to\infty$, the dividend integral increases to its counterpart over $[0,\tau^\pi]$. The running-payoff integral also converges to its counterpart up to $\tau^\pi$, since $w(U_s^\pi)-w(0)\geq0$ before ruin and the discounted integral of the constant $w(0)$ converges.  The random variables inside the expectation in \eqref{eq5.1} are uniformly bounded below by $(S\wedge0)-\frac r\theta w(0)^-$.   A second application of Fatou's lemma therefore yields $v^{\pi^*}(x)\geq v^\pi(x)$. Since $\pi\in\mathcal D$ was arbitrary, $v^{\pi^*}(x)\geq V_{\mathcal D}(x)$ for $x\geq0$. Combining this inequality with $v^{\pi^*}\leq V_{\mathcal D}$ gives $v^{\pi^*}(x)=V_{\mathcal D}(x)$ for $x\geq0$. Therefore, $\pi^*$ is optimal.
\end{proof}

\section{Proof of Proposition \ref{vf1}}\label{B.1}

Let $Y\eqdef-X$ be the spectrally negative L\'evy process obtained by duality. Denote by $\mathbb P_x^Y$ its law when started at $x$ and by $\mathbb E_x^Y$ the corresponding expectation. For $x\geq0$, define
\begin{equation*}
	I_t\eqdef\inf_{0\leq s\leq t}[Y_s\wedge0],
	\qquad
	\underline Y_t\eqdef Y_t-I_t,
\end{equation*}
and, for $a>0$, $\tau_a\eqdef\inf\{t\geq0:\underline Y_t>a\}$. 

For $a>0$, $x\in[0,a]$, and $q>0$, the computation in the proof of Theorem 1 of \cite{APP2007} yields
\begin{equation}\label{pr_167}
	\mathbb E_x^Y\left[\int_0^{\tau_a}\expo^{-qt}\der I_t\right]=\kappa^{(q)}(x)-\frac{Z^{(q)}(x)}{Z^{(q)}(a)}\kappa^{(q)}(a),
\end{equation}
where $\kappa^{(q)}(x)=\overline Z^{(q)}(x)+\frac{\psi'(0+)}q$.

Theorem 2.8(i) and (iii) of \cite{KKR2013} further give
\begin{equation}\label{eq14}
	\mathbb E_x^Y[\expo^{-q\tau_a}]=\frac{Z^{(q)}(x)}{Z^{(q)}(a)},\qquad q\geq0,
\end{equation}
and, for every Borel set $B\subseteq[0,a)$,
\begin{equation}\label{th_2.8}
	\mathbb E_x^Y\left[\int_0^{\tau_a}\expo^{-qt}\uno_{\{\underline Y_t\in B\}}\der t\right]=\int_B\left[\frac{Z^{(q)}(x)}{Z^{(q)}(a)}W^{(q)}(a-y)-W^{(q)}(x-y)\right]\der y.
\end{equation}

We now prove the representation in \eqref{v^{b}}. Define
\begin{align}
	f_1(x) &\eqdef \E_x \Bigg[ \int_{[0,\tau^{b}]} \expo^{-\theta t}\der L_t^b+S\expo^{-\theta \tau^{b}}\Bigg],\notag\\
	f_2(x) &\eqdef \E_x \Bigg[ \int_0^{\tau^{b}} \expo^{-\theta t}w(U_t^{b}) \der t\Bigg]\label{f_2_1}.
\end{align}

For $0\leq x\leq b$, $(b-U^{b}_{t},L^{b}_{t})_{t\leq\tau^{b}}$ under $\Pro_{x}$ has the same law as $(\underline{Y}_{t},-I_{t})_{t\leq\tau_{b}}$ under $\Pro^{Y}_{b-x}$. Therefore, \eqref{pr_167} and \eqref{eq14} yield
\begin{equation}\label{f_1}
	f_1(x) =-\E^{Y}_{b-x}\biggl[\int_0^{\tau_b}\expo^{-\theta t}\der I_t\biggr]+S\E^{Y}_{b-x}[\expo^{-\theta\tau_{b}}]=
	- \kappa^{(\theta)}(b-x) + \frac{Z^{(\theta)}(b-x)}{Z^{(\theta)}(b)}\big[\kappa^{(\theta)}(b)+S\big],
\end{equation}
Moreover, $f_{1}(x)=x-b+f_{1}(b)$ if $x>b$.

\begin{lema}
	Let $f_2(x)$ be as in (\ref{f_2_1}). Then, for $0 \leq x \leq b$,	
	\begin{multline}\label{eq17}
		f_2(x) = \frac{1}{\theta} \Bigg[\frac{Z^{(\theta)}(b-x)}{Z^{(\theta)}(b)} \Big(w(b) Z^{(\theta)}(b) 
		-  w(0) - \int_0^b w^{\prime}_{+}(y)Z^{(\theta)}(y)\der y\Big) \\- w(b)Z^{(\theta)}(b-x) + w(x) + \int_x^b w^{\prime}_{+}(y) Z^{(\theta)}(y-x) \der y\Bigg].
	\end{multline}
	Furthermore, $f_{2}(x)=f_{2}(b)$ if $x>b$.
	
\end{lema}

\begin{proof}
	
	For $0\leq x\leq b$, the duality relation gives
	\[
	f_2(x)
	=
	\mathbb E_{b-x}^Y\left[
	\int_0^{\tau_b}\expo^{-\theta t}
	w(b-\underline Y_t)\,\der t
	\right].
	\]
	Integrating $y\mapsto w(b-y)$ against the resolvent measure in \eqref{th_2.8} gives
	\begin{equation*}
		\E^{Y}_{b-x} \bigg[ \int_0^{\tau_b} \expo^{-\theta t} w(b - \underline{Y}_t) \der t\bigg] =  \int_0^b w(b - \hat{y}) \bigg[\frac{Z^{(\theta)}(b-x)}{Z^{(\theta)}(b)} W^{(\theta)}(b-\hat{y}) - W^{(\theta)}(b-x-\hat{y})\bigg] \der \hat{y}.
	\end{equation*}
	Since $w$ is continuous and concave, it is absolutely continuous on $[0,b]$. After the change of variables $y=b-\hat y$, $\der\hat y=-\der y$, integration by parts gives
	\begin{align*}
		f_2 (x) &=   \int_0^b w(y) \bigg[ \frac{Z^{(\theta)}(b-x)}{Z^{(\theta)}(b)}W^{(\theta)}(y) -W^{(\theta)}(y-x)\bigg]\der y\\
		&=  \frac{Z^{(\theta)}(b-x)}{Z^{(\theta)}(b)}  \int_0^b w(y) W^{(\theta)}(y)\der y - \int_x^b w(y) W^{(\theta)}(y - x)\der y\\
		&=\frac{1}{\theta}  \bigg[\frac{Z^{(\theta)}(b-x)}{Z^{(\theta)}(b)}\bigg[w(b) Z^{(\theta)}(b) 
		-  w(0) - \int_0^b w^{\prime}_{+}(y)Z^{(\theta)}(y)\der y\bigg] \notag\\
		&\quad- w(b)Z^{(\theta)}(b-x) + w(x) + \int_x^b w^{\prime}_{+}(y) Z^{(\theta)}(y - x) \der y\bigg].
	\end{align*}
\end{proof}
Finally, the definitions of $g_1$, $A$, and $\kappa^{(\theta)}$ give
\begin{equation*}
	\kappa^{(\theta)}(b)+S-\frac r\theta\left[w(0)+\int_0^b w'_+(y)Z^{(\theta)}(y)\der y\right]=g_1(b)-A.
\end{equation*}
Combining \eqref{f_1} and \eqref{eq17} with $v^b=f_1+rf_2$ yields \eqref{v^{b}} for $0\leq x\leq b$. For $x>b$, the identities $f_1(x)=x-b+f_1(b)$ and $f_2(x)=f_2(b)$ give $v^b(x)=x-b+v^b(b)$.

\section{Derivation of the two-threshold representation}
\label{two-threshold-value}

Fix $0<a<b$ and $a<x\leq b$, and write $B=b-a$. Under $\Pro_x$, the duality relation used above identifies $(b-\widehat U_t^b,\widehat L_t^b)_{t\leq\eta^{a,b}}$ with $(\underline Y_t,-I_t)_{t\leq\tau_B}$ under $\Pro^Y_{b-x}$. On $\{\eta^{a,b}<\infty\}$, the surplus at liquidation is $a$, which is paid as a lump-sum dividend and leaves the controlled surplus at zero. The corresponding terminal payment in the dual representation is $a+S$ on $\{\tau_B<\infty\}$. Consequently,
\begin{align*}
	v^{a,b}(x) &=-\E^Y_{b-x}\left[\int_0^{\tau_B}\expo^{-\theta t}\der I_t\right]+(a+S)\E^Y_{b-x}\left[\expo^{-\theta\tau_B}\right]+r\E^Y_{b-x}\left[\int_0^{\tau_B}\expo^{-\theta t}w(b-\underline Y_t)\der t\right].
\end{align*}
Applying \eqref{pr_167}, \eqref{eq14}, and the resolvent identity
\eqref{th_2.8}, now on $[0,B]$, gives
\begin{align}\label{two-threshold-resolvent}
	v^{a,b}(x)&=-\kappa^{(\theta)}(b-x)+\frac{Z^{(\theta)}(b-x)}{Z^{(\theta)}(b-a)}\bigl[\kappa^{(\theta)}(b-a)+a+S\bigr]\notag\\
	&\quad+r\int_0^{b-a}w(b-y)\left[\frac{Z^{(\theta)}(b-x)}{Z^{(\theta)}(b-a)}W^{(\theta)}(b-a-y)-W^{(\theta)}(b-x-y)\right]\der y.
\end{align}
After the change of variables $z=b-y$, the two resolvent integrals become
\begin{equation*}
	\frac{Z^{(\theta)}(b-x)}{Z^{(\theta)}(b-a)}\int_a^b w(z)W^{(\theta)}(z-a)\der z-\int_x^b w(z)W^{(\theta)}(z-x)\der z.
\end{equation*}
Since $w$ is continuous and concave, it is absolutely continuous on compact intervals. Integration by parts, using
$Z^{(\theta)\prime}=\theta W^{(\theta)}$, yields, for $c\in\{a,x\}$,
\begin{equation}\label{two-threshold-integration-parts}
	\theta\int_c^b w(z)W^{(\theta)}(z-c)\der z
	=w(b)Z^{(\theta)}(b-c)-w(c)
	-\int_c^b w'_+(z)Z^{(\theta)}(z-c)\der z.
\end{equation}
Substituting \eqref{two-threshold-integration-parts} into
\eqref{two-threshold-resolvent}, the two terms involving
$w(b)Z^{(\theta)}(b-x)$ cancel. Since
$m=(r/\theta)w'_+$, the coefficient of
$Z^{(\theta)}(b-x)/Z^{(\theta)}(b-a)$ is exactly $G(a,b)$ as defined in
\eqref{G_ab}. This proves \eqref{v_ab_liq}. Together with the immediate
liquidation and affine continuation identities in \eqref{e2}, it proves the
representation of $v^{a,b}$ on the whole state space.


\begin{thebibliography}{99}
	
	\bibitem{APP2007}
	\sc Avram, F., Palmowski, Z. and Pistorius, M.R. 
	\rm On the optimal dividend problem for a spectrally negative L\'evy process. 
	{\em Ann. Appl. Probab.} {\bf 17}(1), 156--180, (2007).
	
	\bibitem{AR2018}
	\sc Alwohaibi, M. and Roman, D.
	\rm ALM models based on second order stochastic dominance.
	{\em Computational Management Science} {\bf 15}, 187--211, (2018).
	
	\bibitem{AM2005}
	\sc Azcue, P. and Muler, N.
	\rm Optimal reinsurance and dividend distribution policies in the Cram\'er--Lundberg model.
	{\em Mathematical Finance} {\bf 15}(2), 261--308, (2005).

	\bibitem{AT2012}
	\sc Albrecher, H. and Thonhauser, S.
	\rm On optimal dividend strategies in insurance with a random time horizon.
	In: {\em Stochastic Processes, Finance and Control}, 157--180, World Scientific, (2012).
	
	\bibitem{BKY2013}
	\sc Bayraktar, E., Kyprianou, A. E. and Yamazaki, K.
	\rm On optimal dividends in the dual model.
	{\em ASTIN Bull.} {\bf 43}(3), 359--372, (2013).	
	
	\bibitem{BFP2009}
	\sc Brown, J.R., Fazzari, S.M. and Petersen, B.C.
	\rm Financing innovation and growth: Cash flow, external equity,
	and the 1990s R\&D boom.
	{\em Journal of Finance} {\bf 64}(1), 151--185, (2009).
	
	
	\bibitem{BP2011}
	\sc Brown, J.R. and Petersen, B.C.
	\rm Cash holdings and R\&D smoothing.
	{\em Journal of Corporate Finance} {\bf 17}(3), 694--709, (2011).
	
	
	\bibitem{CKS2011}
	\sc Chan, T., Kyprianou, A.E. and Savov, M.
	\rm Smoothness of scale functions for spectrally negative L\'evy processes.
	{\em Probability Theory and Related Fields} {\bf 150}, 691--708, (2011).
	
	 \bibitem{EY}
	 \sc Egami, M., Yamazaki, K. \rm Precautionary measures for credit risk management
	 in jump models. {\em Stochastics}, {\bf 85(1)}, 111--143, (2013).
	
	\bibitem{FW2006}
	\sc Faulkender, M. and Wang, R.
	\rm Corporate financial policy and the value of cash.
	{\em Journal of Finance} {\bf 61}(4), 1957--1990, (2006).
	
	
	
	\bibitem{JMP2024}
	\sc Junca, M., Moreno-Franco, H.A. and P\'erez, J.-L.
	\rm An optimal multibarrier strategy for a singular stochastic control problem with a state-dependent reward.
	{\em Appl. Math. Optim.} {\bf 90}, 37, (2024).

	\bibitem{JP2012}
	\sc Jiang, Z. and Pistorius, M.R.
	\rm Optimal dividend distribution under Markov regime switching.
	{\em Finance Stoch.} {\bf 16}(3), 449--476, (2012).
	
	\bibitem{KHSV2010}
	\sc Klein Haneveld, W.K., Streutker, M.H. and Van der Vlerk, M.H.
	\rm An ALM model for pension funds using integrated chance constraints.
	{\em Annals of Operations Research} {\bf 177}(1), 47--62, (2010).
	
	\bibitem{KKR2013}
	\sc Kuznetsov, A., Kyprianou, A.E. and Rivero, V.
	\rm The theory of scale functions for spectrally negative L\'evy processes.
	{\em L\'evy Matters II}, Lecture Notes in Mathematics, vol. 2061, Springer, Berlin, 97--186, 2013.
	
	\bibitem{Kyp2014}
	\sc Kyprianou, A.E.
	\rm Fluctuations of L\'evy processes with applications: Introductory lectures.
	{\em Universitext}, 2nd ed., Springer, Berlin, Heidelberg, (2014).

	\bibitem{LL2020}
	\sc Lindensj\"o, K. and Lindskog, F.
	\rm Optimal dividends and capital injection under dividend restrictions.
	{\em Math. Meth. Oper. Res.} {\bf 92}, 461--487, (2020).
	
	\bibitem{Loeffen08}
	\sc Loeffen, R.
	\rm An optimal dividends problem with a terminal value for spectrally negative
	L\'evy processes with a completely monotone jump density.
	{\em Journal of Applied Probability} {\bf 46}(1), 85--98, (2009).
	
	\bibitem{MNPY2024}
	\sc Mata L\'opez, D., Noba, K., P\'erez, J.-L. and Yamazaki, K.
	\rm Optimal dividends and capital injection: A general L\'evy model with extensions to regime-switching models.
	{\em Insur. Math. Econ.} {\bf 119}, 210--225, (2024).
	
	
	\bibitem{Protter2005}
	\sc Protter, P.
	\rm Stochastic Integration and Differential Equations.
	2nd ed.
	{\em Applications of Mathematics} {\bf 21},
	Springer, Berlin, (2005).
	
	\bibitem{SS2007}
	\sc Shaked, M. and Shanthikumar, J.G.
	\rm Stochastic orders.
	{\em Springer Series in Statistics}, Springer, New York, (2007).
	
	 \bibitem{YW2026}
	 \sc Yan, K. and Wang, W.
	 \rm Optimal dividend and capital injection under Markov modulated spectrally positive risk models.
	 {\em Commun. Stat. Theory Methods} {\bf 55}(4), 1347--1369, (2026).

	\bibitem{YW2013}
	\sc Yin, C. and Wen, Y.
	\rm Optimal dividend problem with a terminal value for spectrally positive L\'evy processes.
	{\em Insurance: Mathematics and Economics} {\bf 53}(3), 769--773, (2013).
	
	\bibitem{ZDZ2022}
	Y. Zhao, H. Dong, and W. Zhong,
	Equilibrium dividend strategies for spectrally negative L\'evy processes with time value of ruin and random time horizon,
	\emph{Communications in Statistics -- Theory and Methods} \textbf{51} (2022), no.~14, 4757--4780.
	
	\bibitem{ZWYCh2015}
	\sc Zhao, Y., Wang, R., Yao, D. and Chen, P.
	\rm Optimal dividends and capital injections in the dual model with a random time horizon.
	{\em J. Optim. Theory Appl.} {\bf 167}(1), 272--295, (2015).
	
	\bibitem{ZYC2023}
	Y. Zhao, C. Ye, and G. Cheng,
	Equilibrium dividend strategies in the dual model with a random time horizon,
	\emph{Applied Mathematics: A Journal of Chinese Universities} \textbf{38} (2023), no.~4, 510--522.
	
\end{thebibliography}
\end{document}